\documentclass[a4paper,11pt]{article}
\usepackage[T1]{fontenc}
\usepackage{lmodern}
\usepackage[margin=29mm]{geometry}
\usepackage{amsmath,amssymb,amsthm,microtype}
\usepackage[hidelinks]{hyperref}
\usepackage{color}
\usepackage{algorithm}
\usepackage{algpseudocode}
\usepackage{graphicx}
\usepackage{float}
\usepackage{placeins}

\numberwithin{equation}{section}
\newtheorem{theorem}{Theorem}

\newtheorem{lemma}[theorem]{Lemma}
\newtheorem{proposition}[theorem]{Proposition}
\newtheorem{corollary}[theorem]{Corollary}
\newtheorem{remark}{Remark}

\newcommand{\R}{\mathbb R}

\renewcommand{\d}{\mathrm d}

\allowdisplaybreaks[1]

\def\({\begin{eqnarray}}
\def\){\end{eqnarray}}
\def\[{\begin{eqnarray*}}
\def\]{\end{eqnarray*}}

\def\part#1#2{\frac{\partial #1}{\partial #2}}

\def\d{\mathrm{d}}

\def\eps{\varepsilon}

\newcommand\Vset{V}
\newcommand\Eset{E}

\newcommand\E{\mathcal{E}}
\newcommand\Ekin{\E_{\mathrm{kin}}}
\newcommand\Emet{\E_{\mathrm{met}}}

\title{Optimal transportation networks with non-Newtonian flows}

\author{A. Alkhaled\footnote{Mathematical and Computer Sciences and Engineering Division, King Abdullah University of Science and Technology, Thuwal 23955-6900, Kingdom of Saudi Arabia. Email: {\it ahmad.alkhaled@kaust.edu.sa}}, J. Haskovec\footnote{Mathematical and Computer Sciences and Engineering Division, King Abdullah University of Science and Technology, Thuwal 23955-6900, Kingdom of Saudi Arabia. Email: {\it jan.haskovec@kaust.edu.sa}}, K. Nik\footnote{Mathematical and Computer Sciences and Engineering Division, King Abdullah University of Science and Technology, Thuwal 23955-6900, Kingdom of Saudi Arabia. Email: {\it katerina.nik@kaust.edu.sa}} }

\date{}

\begin{document}
\maketitle

\begin{abstract}
We introduce and analyze a generalization of the Hu--Cai model for optimal transportation networks to non-Newtonian power-law fluids. The model is based on minimization of an energy functional
combining pumping and metabolic costs, constrained by a nonlinear Kirchhoff system. We derive dual and flux-based variational formulations and characterize the minimizers for different regimes
of the metabolic exponent $\gamma>0$. For $\gamma>1$, the unique global minimizer is characterized through a discrete $p$-Laplacian
equation. For $\gamma=1$, the extreme points of the set of global minimizers have acyclic support, while for $0<\gamma<1$, every local minimizer has acyclic support and every spanning tree supports a local minimizer. The suitably rescaled $\gamma\to 0^+$ limit leads to a minimum-length forest problem. Using subdifferential calculus, we construct and explicitly characterize global energy-dissipating gradient flows, including
the activation and extinction of edges. The flows are unique for $\gamma\geq1$ and unique within the absorbing class for $0<\gamma<1$.
Finally, we compare numerical methods based on iteratively reweighted $\ell^1$ minimization and discrete descent on spanning trees. Numerical experiments demonstrate the effectiveness of
hybrid methods combining flux optimization with single-edge exchanges, both in terms of energy minimization and computational efficiency.
\end{abstract}
\vspace{2mm}

\vspace{2mm}


%\tableofcontents

%%%%%%%%%%%%%%%%%%%%%%%%%%%%%%%%%%%%%%%%%%%%%%%%%
\section{Introduction}\label{sec:intro}

The discrete network formation model of Hu and Cai \cite{Hu-Cai, Hu-Cai-19} describes an optimal transportation 
structure where a newtonian fluid is being transported through a system of interconnected pipes.
The flow of the fluid is assumed to be laminar (Poiseuille flow) and the optimality is expressed
in terms of an energy functional consisting of a kinetic (pumping) and material (metabolic) cost terms,
constrained by a local mass conservation law. This modeling ansatz has been applied primarily
in biological \cite{HJKM:2019, HMP:2023, Papa:2018} and engineering \cite{Leite:2024, Lona:2022} contexts.
Its analytical properties have been studied in, e.g., \cite{HMP:2015, HMPS:2016, BHMR:2019, HKM:2019, HKM:2019b, HMP:2022, HV:2024, AH:2026}.
Numerical approaches to the optimization of discrete networks have been investigated in \cite{HKM:2019, HV:2024, H:2025},
while numerical discretizations and simulations of the related continuum models have been developed in, e.g., \cite{AAFM:2016, HMPS:2016, ABHMS:2017, FJMP:2019, HZW:2021, ABHMR:2022, ABC:2024, ABHMR:2025, HMZ:2026}.

In this paper we introduce a generalization of the model where the transported fluid is assumed to be non-Newtonian.
In particular, we focus on the so-called \emph{power-law fluids} whose shear stress is proportional to a power of the shear rate.
This has important applications in particular in modeling the cardiovascular system,
since blood is known to be a shear-thinning non-Newtonian fluid \cite{Lynch}.

The introduction of a power-law constitutive relation leads to a nonlinear Kirchhoff system accounting for local mass conservation.
We establish its solvability under the condition that the sources and sinks balance on each connected component of the active network. We derive two complementary variational formulations of the constrained energy functional: a dual formulation in terms of pressures, which establishes convexity of the pumping cost with
respect to the conductivities, and a reduced formulation in terms of fluxes, which eliminates the nonlinear Kirchhoff constraint.
In particular, the latter reveals that, up to a multiplicative constant, the flux optimization problem depends on the rheological parameter $\eta$ and the metabolic exponent $\gamma$ only through the effective exponent
\[
 m=\frac{\gamma(\eta+1)}{1+\eta\gamma}.
\]

We characterize the minimizers of the constrained energy separately in the three regimes $\gamma>1$, $\gamma=1$ and $0<\gamma<1$. In the strictly convex case $\gamma>1$, the unique global minimizer
is characterized in terms of the solution of a discrete $p$-Laplacian equation. For $\gamma=1$, we prove that the extreme points of the set of global minimizers are precisely its elements
with acyclic support. For $0<\gamma<1$, every local minimizer has acyclic support and, conversely, every spanning tree supports a
local minimizer. These topological results extend those established for Newtonian fluids in \cite{BHMR:2019,HV:2024} and demonstrate
that the qualitative dependence of the optimal network topology on the metabolic exponent persists for power-law fluids.
Moreover, we characterize the pointwise limit of the suitably rescaled energy functional as $\gamma\to0^+$, identifying its minimization with a minimum-length forest problem, which reduces
to the minimum spanning tree problem under an appropriate condition on the source--sink distribution.

A further contribution of this paper is the construction and explicit characterization of global gradient flows of the constrained energy for all $\eta,\gamma>0$.
In contrast to the classical differentiation of the energy at strictly positive conductivities, we employ a subdifferential formulation that also accounts for vanishing conductivities and
disconnected active networks. This extends the existence theory developed for the Newtonian model in \cite{HKM:2019}.
For $\gamma\geq1$, we construct the unique global convex subgradient flow, while for $0<\gamma<1$ we construct a minimum-norm Fr\'echet-subgradient flow, unique within the absorbing class. In particular, the latter flow is sticky,
i.e., vanishing conductivities remain zero, whereas inactive edges may become active in the convex regimes.
In all cases, the energy dissipation identity ensures solvability of the nonlinear Kirchhoff system throughout the evolution.

The numerical part of the paper exploits the reduced flux formulation and the acyclic structure of minimizers in the nonconvex regime. We implement and compare two variants of
iteratively reweighted $\ell^1$ minimization and two variants of discrete descent based on edge exchanges between spanning trees, as well as combinations of these methods.
Numerical experiments on a leaf-shaped graph with 122 vertices and 323 edges demonstrate the computational advantage of combining reweighted $\ell^1$ minimization with an exhaustive search of
the single-edge exchange neighborhood of the resulting tree. For the graph considered, these hybrid methods provide lower median energies and shorter median runtimes than standalone random discrete descent. Moreover, their median energies equal the minimum spanning tree cost for $m=0$,
%Moreover, they recover the exact minimum spanning tree cost 
%in all evaluation runs for $m=0$, 
while all methods based on reweighted $\ell^1$ minimization recover the exact shortest-path transport cost for $m=1$.
The experiments thus illustrate the effectiveness of combining continuous flux optimization with discrete optimization of the network topology.

This paper is organized as follows. In Section~\ref{sec:model} we derive the network formation model for power-law fluids.
Section~\ref{sec:overview} presents an overview of the main analytical results.
In Section~\ref{sec:aux} we establish the auxiliary results concerning solvability of the nonlinear Kirchhoff system, the dual and flux-based formulations of the energy, and its subdifferential characterization. Section~\ref{sec:proofs} contains the proofs of the main theorems. Finally, Section~\ref{sec:numerics} presents the
numerical algorithms and a comparison of their performance.

%%%%%%%%%%%%%%%%%%%%%%%%%%%%%%%%%%%%%%%%%%%
\section{The model}\label{sec:model}

The discrete network formation model is posed on a prescribed undirected connected graph
$G=(\Vset,\Eset)$, consisting of a finite set of vertices $\Vset$ with $|\Vset|\geq 2$, also called nodes, and a finite set of edges $\Eset$.
Any pair of vertices is connected by at most one edge and no vertex is connected to itself (i.e., the graph does not contain ``self-loops").
The edge  between vertices $i\in\Vset$ and $j\in\Vset$ is denoted by $(i,j)\in \Eset$. Since the graph is undirected we refer by $(i,j)$ and $(j,i)$ to the same edge.
For each edge $(i,j)\in\Eset$ of the graph $G$ we prescribe its length $L_{ij}=L_{ji}>0$.
Moreover, at each vertex $i\in\Vset$ we prescribe $S_i$ the strength of the flow source ($S_i>0$) or sink ($S_i<0$),
and impose the global mass conservation 
\(  \label{eq:Szero}
   \sum_{i\in\Vset} S_i = 0.
\)

%Throughout the paper we assume that the graph $G$ is connected, i.e., that every pair of vertices in $\Vset$ is connected by an undirected path (sequence of edges) in $\Eset$.
We interpret the graph $G=(\Vset,\Eset)$ as a system of interconnected pipes, and in each node $i\in\Vset$ we have the pressure $P_i\in\R$ of the fluid flowing through the network.
The oriented flux (flow rate) from vertex $i\in\Vset$ to $j\in\Vset$ is denoted by $Q_{ij}$; obviously, we have the antisymmetry $Q_{ij}=-Q_{ji}$.
We assume that the flow through each edge $(i,j)\in\Eset$ is steady, fully developed, incompressible and laminar, taking place in a straight circular pipe with no-slip boundary conditions.
Under these assumptions, the pressure gradient determines the shear stress profile
\[
   \tau_{ij}(r) = \frac{|P_i-P_j|}{2L_{ij}} r,
\]
where $\tau_{ij}$ denotes the magnitude of the shear stress at radial distance $r>0$ from the pipe axis.
If the fluid has a constitutive law $\tau=f(\dot\gamma)$, then formally
\[
   \dot\gamma_{ij}(r) = f^{-1}\left( \frac{|P_i-P_j|}{2 L_{ij}} r \right),
\]
where $ \dot\gamma_{ij}$ is the magnitude of the shear rate.
The magnitude of the flow through the edge $(i,j)$, which is a pipe with radius $R_{ij}>0$, is
\[
   |Q_{ij}| = \pi\int_0^{R_{ij}} r^2 f^{-1}\left( \frac{|P_i-P_j|}{2 L_{ij}} r \right) \d r.
\]
For {power-law fluids} we have $\tau = \kappa\dot\gamma^n$ with parameters $\kappa$, $n>0$.
%For shear-thinning fluids we have $n<1$, while for shear-thickening fluids $n>1$.
Then
\[
   |Q_{ij}| = \frac{\pi n}{3n+1} R_{ij}^{3+1/n} \left( \frac{|P_i-P_j|}{2\kappa L_{ij}} \right)^\frac{1}{n}.
\]
For notational convenience, we shall work with $\eta:=1/n$ in the sequel.
For shear-thickening fluids we have $\eta<1$, while for shear-thinning fluids $\eta>1$.
In particular, blood exhibits shear-thinning behavior, with representative power-law parameters
corresponding to $\eta\approx 1.29$, see \cite{Lynch}.

We introduce the edge conductivities $C_{ij} := \frac{\pi}{3+\eta} (2\kappa)^{-\eta} R_{ij}^{3+\eta}$.
Then we have
\begin{equation}  \label{def:Qij}
Q_{ij}[C]=\frac{C_{ij}}{L_{ij}^{\eta}}
|P_i-P_j|^{\eta-1}(P_i-P_j).
\end{equation}
The local mass conservation in each vertex is expressed as
\begin{equation} \label{eq:balance}
   \sum_{j\in N(i)}  Q_{ij} = S_i \qquad \text{for all~}i\in \Vset,
\end{equation}
where $N(i)$ denotes the set of neighbors of $i$, i.e.,
the set of vertices connected to $i\in\Vset$ through an edge,
$N(i) := \{ j\in\Vset;\, (i,j)\in\Eset \}.$
Using \eqref{def:Qij}, we arrive at
\( \label{eq:K}
   \sum_{j\in N(i)} \frac{C_{ij}}{L_{ij}^\eta} {|P_i-P_j|^{\eta-1}} (P_i-P_j) = S_i\qquad \text{for all~}i\in \Vset,
\)
which, for given values of conductivities %$(C_{ij})_{(i,j)\in\Eset}$,
$C_{ij}\geq 0$, is a discrete weighted $(\eta+1)$-Laplacian system for the pressures $(P_i)_{i\in\Vset}$. Multiplication by $\phi\in\mathbb R^{|\Vset|}$ and summation over $i\in\Vset$ yields its symmetrized version
\begin{equation}  \label{eq:Kweak}
  \sum_{(i,j)\in E}\frac{C_{ij}}{L_{ij}^{\eta}}
|P_i-P_j|^{\eta-1}(P_i-P_j)(\phi_i-\phi_j)
=\sum_{i\in V}S_i\phi_i.
\end{equation}

The hydraulic power dissipated by the flow through the edge $(i,j)\in\Eset$ is
\[
   Q_{ij}(P_i-P_j) = \frac{|Q_{ij}|^\frac{\eta+1}\eta}{C_{ij}^{1/\eta}} L_{ij}
   = \frac{C_{ij}}{L_{ij}^\eta} {|P_i-P_j|^{\eta+1}},
\]
where here and in the sequel we use the convention
\begin{equation} \label{eq:convention}
 \frac{|q|^{(\eta+1)/\eta}}{c^{1/\eta}}
 :=
 \begin{cases}
 |q|^{(\eta+1)/\eta}c^{-1/\eta}, & c>0,\\
 0, & c=0,\ q=0,\\
 +\infty, & c=0,\ q\neq0.
 \end{cases}
\end{equation}
The total energy expenditure for pumping the fluid through the network is therefore
\(   \label{def:Ekin}
     \Ekin[C] := \sum_{(i,j)\in\Eset} L_{ij} \frac{ |Q_{ij}|^\frac{\eta+1}\eta}{C_{ij}^{1/\eta}} 
      =  \sum_{(i,j)\in\Eset} \frac{C_{ij}}{L_{ij}^{\eta}} {|P_i-P_j|^{\eta+1}},
\)
with pressures calculated from the nonlinear Kirchhoff law \eqref{eq:K}. Choosing $\phi:=P$ in \eqref{eq:Kweak} gives
\begin{equation} \label{eq:poweridentity}
   \Ekin[C]=\sum_{i\in V}S_iP_i.
\end{equation}

In the spirit of the model \cite{Hu-Cai} we extend the energy functional by a material cost term,
accounting for the metabolic expenditure of maintaining the transportation structure.
In particular, for blood vessel networks, the metabolic cost $\Emet^{ij}$ of maintaining a vessel $(i,j)\in\Eset$
is typically assumed to be proportional to its volume, see \cite{Murray}.
For a cylindrical vessel of radius $R_{ij}$ and length $L_{ij}$, this gives
$\Emet^{ij} \sim R_{ij}^2 L_{ij}$.
Since $C_{ij} \sim R_{ij}^{3+\eta}$, we arrive at the power law
\[
   \Emet^{ij} \sim C_{ij}^{\gamma}L_{ij}  % \qquad \mbox{with }   \gamma=\frac{2}{3+\eta}.
\]
with $\gamma=\frac{2}{3+\eta}$.
For models of leaf venation, the metabolic cost is due to the effective loss of photosynthetic power at the projected area of the venation cells on the leaf surface, which is proportional to
$R_{ij}L_{ij}\sim C_{ij}^{1/(3+\eta)}L_{ij}$,
so that $\gamma=1/(3+\eta)$.
For the sake of generality, we shall treat $\gamma>0$ as an independent modeling parameter in the sequel.
The total metabolic cost of the network is then
\(   \label{def:Emet}
   \Emet[C] :=  \frac{\nu}{\gamma} \sum_{(i,j)\in\Eset} L_{ij} C_{ij}^\gamma,
\)
with proportionality constant $\nu > 0$.

We therefore arrive at the total energy cost functional
\(  \label{def:E}
  \E[C] := \sum_{(i,j)\in\Eset}
\left(  \frac{C_{ij}}{L_{ij}^{\eta}}|P_i-P_j|^{\eta+1}  +\frac{\nu}{\gamma}L_{ij}C_{ij}^{\gamma}
\right),
\)
constrained by the nonlinear Kirchhoff system \eqref{eq:K}.
%If $C$ is such that \eqref{eq:K} is not solvable, we formally set $\E[C]:=+\infty$.
The energy functional is to be minimized over the convex set $\mathcal C$ of symmetric matrices with nonnegative elements,
\[ %\label{def:setC}
    \mathcal C := \left\{ C\in\R^{|V|\times |V|}; \, C_{ij}=C_{ji} \geq 0 \mbox{ for all } i, j\in V, \mbox{ with } C_{ij}=C_{ji}=0 \mbox{ if } (i,j)\notin\Eset \right\},
\]
and we extend both $\E$ and $\Ekin$ by $+\infty$ outside $\mathcal C$ and whenever \eqref{eq:K} is not solvable.
If $C_{ij}=C_{ji}=0$ for any $(i,j)\in\Eset$, then the corresponding edge $(i,j)$ shall be called \emph{inactive} in the sequel.

%%%%%%%%%%%%%%%%%%%%%%%%%%%%%%
\subsection{Notation}
Throughout the paper we shall use the notation
\begin{equation*}
\R^{|\Vset|}_0 := \left\{ v\in\R^{|\Vset|}; \; \sum_{i=1}^{|\Vset|} v_i = 0 
\right\}.
\end{equation*}
For any $a\in\R$ we shall denote its positive part $[a]_+:=\max\{a,0\}$.
For a given matrix of conductivities $C\in\mathcal C$ we introduce the sets of active and, resp., inactive edges by
\begin{equation*} %\label{def:ECEC}
   \Eset_C^+ :=\{(i,j)\in\Eset:\, C_{ij}>0\},\qquad
   \Eset_C^0 := \Eset \setminus \Eset_C^+.
\end{equation*}
%For any vertex $i\in\Vset$ we introduce the set of its neighbors $N(i):=\{j\in\Vset:\, (i,j)\in\Eset\}$.
%For a given $C\in\mathcal C$ we then define
%\begin{equation*} %\label{def:NC}
%N_C^+(i)=\{j\in N(i):\, C_{ij}>0\}.        
%\end{equation*}
Moreover, we define the admissible set of conductivities compatible with $S\in\R_0^{|\Vset|}$,
\begin{equation}\label{def:CS}
 \mathcal C_S
 :=\left\{C\in\mathcal C:
       \sum_{i\in K}S_i=0
       \text{ for every connected component }K
       \text{ of }(V,E_C^+)\right\}.
\end{equation}
For $C\in\mathcal C_S$ we denote the (possibly empty) set
\begin{equation*}
   \mathcal P(C):= \left\{P\in\mathbb R^{|V|}_0:\,
    P\text{ solves }\eqref{eq:K} \right\}.  
\end{equation*}
Throughout the paper, derivatives, subdifferentials and gradient flows of $\E$ with respect to the conductivities are understood with respect to the Euclidean structure where conductivities are treated as vectors in
$\R^{|\Eset|}$, counting each undirected edge once.
In particular, $\mathcal C$ is identified with the
nonnegative orthant of $\R^{|\Eset|}$.
We equip $\R^{|\Eset|}$ with the Euclidean scalar product
\begin{equation*}
 \langle C,D\rangle
 :=\sum_{(i,j)\in\Eset}C_{ij}D_{ij}
\end{equation*}
and the induced norm
\begin{equation*}
 \|C\|:=\langle C,C\rangle^{1/2}.
\end{equation*}
Finally, for any $\alpha>0$, the mapping $s\mapsto |s|^{\alpha-1}s$ is understood by continuous extension at $s=0$, where its value is zero.

%%%%%%%%%%%%%%%%%%%%%%%%%%%%%%
\section{Overview of analytical results}\label{sec:overview}
Our main analytical results regarding the minimization of the energy functional \eqref{def:E} constrained by \eqref{eq:K} are summarized in the following three theorems, separately for the strictly convex case $\gamma>1$, the convex case $\gamma=1$ and the nonconvex case $0<\gamma<1$. In each of these cases, we characterize the structure of the global or local minimizers, and we write down the explicit formula for the corresponding gradient flow.

%The gradient flow is taken with respect to the Euclidean scalar product on $\R^{|\Eset|}$, i.e., we identify $\mathcal C$ with the nonnegative orthant of $\R^{|\Eset|}$, counting each undirected edge once, and use the scalar product$\langle C,D\rangle=\sum_{(i,j)\in \Eset}C_{ij}D_{ij}$.
The gradient flows constructed in Theorems \ref{thm:main1}, \ref{thm:main2} and \ref{thm:main3} below are global curves $C=C(t)$,
\begin{equation*} %\label{eq:GFcurve}
 C\in C([0,\infty);\mathcal C)
       \cap H^1_{\mathrm{loc}}([0,\infty);\mathcal C),
\end{equation*}
subject to a prescribed initial datum $C(0)=C^0$ with $\E[C^0]<\infty$. They satisfy
\begin{equation}\label{eq:gf-dissipation}
 \E[C(t)]+\int_0^t\sum_{(i,j)\in E}
                  \left|\dot C_{ij}(s) \right|^2\,\d s
 =\E[C^0]\qquad \mbox{for all } t\geq0.
\end{equation}
Consequently, \eqref{eq:K} remains solvable for all $t\geq0$.

In the convex case $\gamma\geq 1$ the trajectory is the unique solution of
\begin{equation}\label{eq:gf-convex}
 \dot C(t) = -\left(\partial\E(C(t))\right)^\circ
 \qquad\mbox{for almost all } t>0,
\end{equation}
where $\partial\E$ denotes the convex subdifferential of $\E$,
\begin{equation*}
 \partial\E(C) := \left\{
 \xi\in\R^{|\Eset|}:\,
 \E[D]\geq\E[C]+\langle\xi,D-C\rangle
 \text{ for all }D\in\R^{|\Eset|} \right\},
\end{equation*}
and $(\partial\E)^\circ$ its element of smallest $\ell^2$-norm.
In the nonconvex case $0<\gamma<1$ we construct the gradient flow as a local first-order characterization given by the minimal-norm Fr\'echet-subgradient flow,
\begin{equation}\label{eq:gf-frechet-flow}
 \dot C(t)=-\bigl(\partial_F\E(C(t))\bigr)^\circ
  \qquad\mbox{for almost all } t>0,
\end{equation}
where $\partial_F\E(C)$ for $C\in\mathcal C_S$ denotes the Fr\'echet subdifferential
\begin{equation*}
 \partial_F\E(C):=
 \left\{\xi\in\R^{|\Eset|}:\,
 \liminf_{\substack{D\to C\\D\neq C}}
 \frac{\E[D]-\E[C]-\langle\xi,D-C\rangle}
      {\|D-C\|}
 \geq0
 \right\},
\end{equation*}
and $\bigl(\partial_F\E(C(t))\bigr)^\circ$ again denotes the element of minimum Euclidean norm.

\begin{theorem}\label{thm:main1}
Let $\eta>0$ and $\gamma>1$. Then the energy cost functional \eqref{def:E}, constrained by \eqref{eq:K}, is strictly convex and
there exists a unique global minimizer $C\in\mathcal C$ on the set $\mathcal{C}$. %given by \eqref{def:setC}.
Moreover, there exists a unique $P\in\mathcal P(C)$ satisfying
\begin{equation} \label{eq:PofC}
 %C_{ij} = (\eta\nu)^{-\frac{1}{\gamma-1}}L_{ij}^{-\frac{\eta+1}{\gamma-1}}|P_i-P_j|^\frac{\eta+1}{\gamma-1}
   |P_i-P_j| = (\eta\nu)^\frac{1}{\eta+1} L_{ij} C_{ij}^\frac{\gamma-1}{\eta+1}
   \qquad\mbox{for all } (i,j)\in\Eset,
\end{equation}
and this pressure solves the discrete $p$-Laplacian equation
\begin{equation}
\label{eq:activeplap}
   \sum_{j\in N(i)}\omega_{ij}|P_i-P_j|^{p-2}(P_i-P_j)=S_i
  \qquad\mbox{for } i\in V,
\end{equation}
with
\begin{equation}
\label{eq:pweights}    
p=\frac{\gamma(\eta+1)}{\gamma-1},\qquad
\omega_{ij}=(\eta\nu)^{-\frac1{\gamma-1}}
L_{ij}^{-\frac{1+\eta\gamma}{\gamma-1}}.
\end{equation}
The global gradient flow \eqref{eq:gf-convex} is given by
\begin{equation} \label{eq:gf-superlinear}
 \dot C_{ij} = \frac{|P^*_i-P^*_j|^{\eta+1}}{\eta L_{ij}^{\eta}} - \nu L_{ij}C_{ij}^{\gamma-1}
\end{equation}
with the unique $P^*\in\mathcal P(C)$ such that
\begin{equation}\label{eq:gf-pressure-superlinear}
 P^*\in\operatorname*{argmin}_{P\in\mathcal P(C)}
                 \sum_{(i,j)\in \Eset_C^0} L_{ij}^{-2\eta} |P_i-P_j|^{2(\eta+1)}.
\end{equation}
\end{theorem}

\begin{theorem}\label{thm:main2}
Let $\eta>0$ and $\gamma=1$. Then the set $M$ of global minimizers of the energy cost functional \eqref{def:E}, constrained by \eqref{eq:K}, is a nonempty, closed and convex subset of $\mathcal{C}$. The extremal points of $M$ represent acyclic subgraphs of $G=(\Vset,\Eset)$, and vice-versa, the acyclic elements of $M$ are extremal points of $M$.
Moreover, for every $C\in M$ there exists
$P\in\mathcal P(C)$ satisfying
\begin{equation} \label{eq:P1}
\begin{cases}
    |P_i-P_j| = (\eta\nu)^\frac{1}{\eta+1} L_{ij}, &\qquad (i,j)\in \Eset_C^+, \\
    |P_i-P_j|\leq(\eta\nu)^{1/(\eta+1)}L_{ij},
    &\qquad (i,j)\in \Eset_C^0.
\end{cases}
\end{equation}
The gradient flow \eqref{eq:gf-convex} is given by
\begin{equation}\label{eq:gf-linear}
 \dot C_{ij} =
 \begin{cases}
  \frac{|P^*_i-P^*_j|^{\eta+1}}{\eta L_{ij}^{\eta}} - \nu L_{ij},&C_{ij}>0,\\
  \left[\frac{|P^*_i-P^*_j|^{\eta+1}}{\eta L_{ij}^{\eta}}-\nu L_{ij} \right]_+,&C_{ij}=0,
 \end{cases}
\end{equation}
where
\begin{equation} \label{eq:gf-pressure-linear}
 P^*\in\operatorname*{argmin}_{P\in\mathcal P(C)}
       \sum_{(i,j)\in E_C^0} \left[ \frac{|P_i-P_j|^{\eta+1}}{\eta L_{ij}^{\eta}} -\nu L_{ij} \right]_+^2.
\end{equation}
\end{theorem}

\begin{theorem}\label{thm:main3}
Let $\eta>0$ and $0<\gamma<1$. Then every local minimizer of \eqref{def:E}, constrained by \eqref{eq:K}, represents an acyclic subgraph of $G=(\Vset,\Eset)$.

Moreover, let $\widetilde\Eset\subseteq\Eset$ be a spanning tree of $G$. Then there exists a strict local minimizer $C\in\mathcal C$ of $\E$ such that
$\Eset_C^+\subseteq\widetilde\Eset$.

The gradient flow \eqref{eq:gf-frechet-flow} satisfies, for almost all $t>0$,
\begin{equation}\label{eq:gf-concave-explicit}
 \dot C_{ij} =
 \begin{cases}
  \frac{|P_i-P_j|^{\eta+1}}{\eta L_{ij}^{\eta}} - \nu L_{ij}C_{ij}^{\gamma-1},&C_{ij}>0,\\
  0,&C_{ij}=0,
 \end{cases}
\end{equation}
with any $P\in\mathcal P(C)$.
It is a unique trajectory within the absorbing class
\begin{equation} \label{eq:gf-absorbing}
 C_{ij}(t)=0\quad\Longrightarrow\quad
 C_{ij}(s)=0\quad\text{for all } s\geq t.
\end{equation}
\end{theorem}

\begin{remark}
The gradient flows in the three regimes discussed in Theorems \ref{thm:main1}, \ref{thm:main2} and \ref{thm:main3} differ in their behavior at zero conductivity, i.e., when $C_{ij}=0$ for some $(i,j)\in\Eset$.
For $0<\gamma<1$, the flow constructed in
Theorem~\ref{thm:main3} is \emph{sticky}: once a conductivity vanishes, it remains zero, so the active edge set $\Eset_{C(t)}^+$ is nonincreasing in time.
For $\gamma\geq1$, inactive edges may become active during the evolution, so the flows are, in general, not sticky.
Indeed, when $C_{ij}=0$, the right-hand side in \eqref{eq:gf-superlinear} is positive whenever $P_i^*\neq P_j^*$.
For $\gamma=1$, \eqref{eq:gf-linear} with $C_{ij}=0$ has positive right-hand side when
$|P_i^*-P_j^*|>(\eta\nu)^{1/(\eta+1)}L_{ij}$.
Thus, activation requires merely a nonzero pressure difference for $\gamma>1$, while a positive pressure threshold must be exceeded for $\gamma=1$.
\end{remark}

Finally, we study the limiting case of \eqref{def:E} as $\gamma\to 0^+$.
By Lemma~\ref{lem:pressure} below, the Kirchhoff system \eqref{eq:K} is solvable, or equivalently
$\Ekin[C]<\infty$, if and only if $C\in\mathcal C_S$.
Consider the rescaled energy
\begin{equation*}
 \E_\gamma^{\mathrm{res}}[C]
 :=\frac{\gamma}{\nu}\E[C]
 =\frac{\gamma}{\nu}\Ekin[C]
   +\sum_{(i,j)\in E}L_{ij}C_{ij}^{\gamma},
 \qquad C\in\mathcal C_S,
\end{equation*}
extended by $+\infty$ to $\mathcal C\setminus\mathcal C_S$.
Obviously, the sets of minimizers of $\E_\gamma^{\mathrm{res}}$ and $\E$ coincide.
The formal limit of $\E_\gamma^{\mathrm{res}}$ as $\gamma\to 0^+$ reads
\begin{equation}\label{def:E0}
 \E_0[C]
 :=
 \begin{cases}
 \displaystyle\sum_{(i,j)\in E_C^+}L_{ij},
       & C\in\mathcal C_S,\\[1ex]
 +\infty,& C\notin\mathcal C_S.
 \end{cases}
\end{equation}
Thus the limiting energy functional $\E_0$ equals the total length of the set of active edges $\Eset^+_C$, constrained by the solvability of the nonlinear Kirchhoff law \eqref{eq:K}.

\begin{theorem}\label{thm:main4}
Let $\mathfrak F_S$ denote the family of forests $F\subseteq \Eset$ such that every connected component $K$ of $(\Vset,F)$ satisfies
$\sum_{i\in K} S_i=0$.
%Write $\ell(F):=\sum_{(i,j)\in F}L_{ij}$.
Then for every $C\in\mathcal C$,
\begin{equation} \label{eq:gamma-zero-pointwise}
 \lim_{\gamma\to 0^+}\E_\gamma^{\mathrm{res}}[C]
 =\E_0[C].
\end{equation}
Moreover,
\begin{equation}\label{eq:gamma-zero-forest}
 \min_{C\in\mathcal C}\E_0[C]
 =\min_{F\in\mathfrak F_S} \sum_{(i,j)\in F} L_{ij}.
\end{equation}
\end{theorem}

Therefore, the limit $\gamma\to 0^+$ can be characterized as follows: A conductivity $C\in\mathcal C_S$ minimizes $\E_0$ if and only if its associated set of active edges $\Eset_C^+$ is a minimum-length forest in $\mathfrak F_S$.
Since $\E_0$ only depends on $\Eset_C^+$, the positive values of $C_{ij}$ for $(i,j)\in\Eset_C^+$ can be chosen arbitrarily.

In particular, if the sources and sinks do not balance on any nonempty proper subset of vertices, i.e., if
% In the particular case when $S$ is such that there are no components with zero total external in- and outflux, i.e., when
\begin{equation}\label{eq:gamma-zero-source-condition}
 \sum_{i\in U}S_i\ne0
 \qquad\text{for every }\emptyset\ne U\subsetneq \Vset,
\end{equation}
then the optimal supports are precisely the minimum spanning trees of $G=(\Vset,\Eset)$ with edge weights $L_{ij}$.
Condition~\eqref{eq:gamma-zero-source-condition} holds, for example, if there is one positive source vertex and a strictly negative sink at every other vertex. We use this setting for the numerical experiments carried out in Section \ref{sec:numerics}.

%%%%%%%%%%%%%%%%%%%%%%%%%%%%%%%%%%%%%%%%%%
\section{Auxiliary results}\label{sec:aux}

\subsection{Solvability of the nonlinear Kirchhoff system}\label{subsec:K}

The next Lemma shows that~\eqref{eq:K} is solvable when every connected component of the active network balances its sources and sinks.

\begin{lemma}
\label{lem:pressure}
Assume the global mass balance~\eqref{eq:Szero}. For $C\in\mathcal C$, system~\eqref{eq:K} is solvable if and only if $C\in\mathcal C_S$, with $\mathcal C_S$ given by \eqref{def:CS}.
%\begin{equation} \label{eq:componentbalance}
%\sum_{i\in K}S_i=0 \quad\text{for every connected component }K\text{ of }(V,E_C^+).
%\end{equation}
The solution is unique up to an additive constant on each connected component of $(\Vset, \Eset^+_C)$. %, and the flux is unique. 
\end{lemma}

\begin{proof}
Suppose first that \eqref{eq:K} admits a solution.
Summing \eqref{eq:K} over a connected component $K$
of $(\Vset,\Eset_C^+)$ and using the antisymmetry
$Q_{ij}=-Q_{ji}$ proves the necessity of $C\in\mathcal C_S$.

Conversely, assume $C\in\mathcal C_S$.
Let $\R^{|\Vset|}_{K,0}$ denote the subspace of
$\R^{|\Vset|}$ consisting of vectors with zero sum
on every connected component of $(\Vset,\Eset_C^+)$.
Define the functional $\mathcal J:\R^{|\Vset|}\to\R$ by
\begin{equation}\label{eq:pressurepotential}
 \mathcal J[\Phi]
 :=
 \frac{1}{\eta+1}
 \sum_{(i,j)\in\Eset}
 \frac{C_{ij}}{L_{ij}^{\eta}}
 |\Phi_i-\Phi_j|^{\eta+1}
 -
 \sum_{i\in\Vset}S_i\Phi_i.
\end{equation}

The linear map
\[
 \Phi \mapsto
 \left(
 \left(\frac{C_{ij}}{L_{ij}^{\eta}}\right)^\frac{1}{\eta+1}
 (\Phi_i-\Phi_j)
 \right)_{(i,j)\in\Eset_C^+}
\]
is injective on $\R^{|\Vset|}_{K,0}$.
Indeed, a vector in its kernel is constant on every
active connected component, and its vanishing sum on each component forces all these constants to vanish.
The $\ell^{\eta+1}$-norm of the image therefore defines
a norm on $\R^{|\Vset|}_{K,0}$.
By equivalence of norms in finite-dimensional spaces,
there exists $a_C>0$ such that
\[
 \sum_{(i,j)\in\Eset}
 \frac{C_{ij}}{L_{ij}^{\eta}}
 |\Phi_i-\Phi_j|^{\eta+1}
 \geq a_C\|\Phi\|_2^{\eta+1}
 \qquad
 \text{for every }\Phi\in\R^{|\Vset|}_{K,0}.
\]
Consequently, the Cauchy--Schwarz inequality gives
\[
 \mathcal J[\Phi]
 \geq
 \frac{a_C}{\eta+1}\|\Phi\|_2^{\eta+1}
 -
 \|S\|_2\|\Phi\|_2.
\]
Since $\eta+1>1$, this proves coercivity of
$\mathcal J$ on $\R^{|\Vset|}_{K,0}$.

Moreover, injectivity of the weighted difference map
implies that any two distinct vectors in
$\R^{|\Vset|}_{K,0}$ have different pressure differences
on at least one active edge.
Strict convexity of $s\mapsto|s|^{\eta+1}$ and positivity
of the active-edge weights therefore imply strict
convexity of $\mathcal J$ on $\R^{|\Vset|}_{K,0}$.
By continuity, coercivity and strict convexity,
$\mathcal J$ has a unique minimizer
$P\in\R^{|\Vset|}_{K,0}$ on this subspace.

By \eqref{def:CS}, adding a constant to $\Phi$ on any connected component of
$(\Vset,\Eset_C^+)$ leaves both terms in
\eqref{eq:pressurepotential} unchanged.
Thus every pressure vector can be normalized to belong
to $\R^{|\Vset|}_{K,0}$ without changing its value of
$\mathcal J$.
Consequently, $P$ also minimizes $\mathcal J$ on
$\R^{|\Vset|}$.

Since $\eta>0$, the functional $\mathcal J$ is convex
and continuously differentiable on $\R^{|\Vset|}$.
Its minimizers are therefore the solutions
of its Euler--Lagrange equation
\[
 0=\frac{\partial\mathcal J}{\partial\Phi_i}[P]
 =
 \sum_{j\in N(i)}
 \frac{C_{ij}}{L_{ij}^{\eta}}
 |P_i-P_j|^{\eta-1}(P_i-P_j)-S_i,
 \qquad i\in\Vset,
\]
which is \eqref{eq:K}.
%Here $|s|^{\eta-1}s$ is understood by continuous extension at $s=0$.
Every other solution of \eqref{eq:K} is therefore
a minimizer of $\mathcal J$.
Subtracting its mean on each active connected component
preserves its value of $\mathcal J$, so the normalized
vector must coincide with the unique minimizer $P$
on $\R^{|\Vset|}_{K,0}$.
Conversely, adding arbitrary constants on the active
connected components preserves \eqref{eq:K}.
This proves uniqueness up to an additive constant on
each connected component of $(\Vset,\Eset_C^+)$.
\end{proof}

Lemma \ref{lem:pressure} states that for any $C\in\mathcal C_S$ the elements of $\mathcal P(C)$ only differ by an additive constant on each connected component of $\Eset^+_C$. We thus have the following corollary.

\begin{corollary} \label{cor:indepQ}
For any $C\in\mathcal C_S$, the fluxes $Q_{ij}=Q_{ij}[C]$ given by \eqref{def:Qij} are independent of the particular choice of $P\in\mathcal P(C)$.
\end{corollary}

%%%%%%%%%%%%%%%%%%%%%%%%%%%%%%%%%%%%%%%%
\subsection{Dual formulation and convexity}
\label{subsec:dual}

The next Lemma expresses the kinetic energy \eqref{def:Ekin} as a supremum of affine functions of $C$.

\begin{lemma}
\label{prop:dual}
For every $C\in\mathcal C$ we have
\begin{equation}
 \Ekin[C]
=\frac{\eta+1}{\eta}
\sup_{\Phi\in\R^{|V|}_0}
\left\{\sum_{i\in\Vset} S_i\Phi_i
-\frac1{\eta+1}\sum_{(i,j)\in \Eset}
\frac{C_{ij}}{L_{ij}^{\eta}}|\Phi_i-\Phi_j|^{\eta+1}\right\}.
\label{eq:dual}
\end{equation}
The supremum is finite and attained if and only if $C\in\mathcal C_S$. In that case, the maximizers are solutions of the nonlinear Kirchhoff equation \eqref{eq:K}
\end{lemma}

\begin{proof}
First assume $C\in\mathcal C_S$ and let
$P\in\mathcal P(C)$.
By the proof of Lemma~\ref{lem:pressure}, the solutions
of \eqref{eq:K} are the minimizers of
$\mathcal J$ defined in \eqref{eq:pressurepotential}.
Consequently, the supremum in \eqref{eq:dual},
whose objective is $-\mathcal J$, is attained at $P$.
By \eqref{def:Ekin} and \eqref{eq:poweridentity},
its value is
\begin{equation*}
 -\mathcal J[P]
 =
 \Ekin[C]-\frac{1}{\eta+1}\Ekin[C]
 =
 \frac{\eta}{\eta+1}\Ekin[C].
\end{equation*}
This proves \eqref{eq:dual} for $C\in\mathcal C_S$
and identifies its maximizers with $\mathcal P(C)$.

On the other hand, if $C\notin\mathcal C_S$, a connected component $K$ of $(\Vset,\Eset^+_C)$ violates the condition in~\eqref{def:CS}. Then define for $t>0$
\[
\Phi_i^t : =t\,\operatorname{sgn}\!\left(\sum_{j\in K}S_j\right)
\left(\mathbf1_K(i)-\frac{|K|}{|V|}\right),\qquad i\in\Vset,
\]
where $\mathbf1_K$ denotes the indicator function of the set $K\subset\Vset$.
Then $\Phi^t\in \R^{|V|}_0$ and is constant on every connected component. Hence
\[
\sum_{(i,j)\in E}\frac{C_{ij}}{L_{ij}^\eta}
|\Phi^t_i-\Phi^t_j|^{\eta+1}=0
\qquad\mbox{and}\qquad
\sum_{i\in\Vset} S_i\Phi^t_i=t\left|\sum_{i\in K}S_i\right|,
\]
and, consequently,
\[
\sup_{t>0}\,
\left\{\sum_{i\in\Vset} S_i\Phi^t_i
-\frac1{\eta+1}\sum_{(i,j)\in \Eset}
\frac{C_{ij}}{L_{ij}^{\eta}}|\Phi^t_i-\Phi^t_j|^{\eta+1}\right\} = \infty.
\]
\end{proof}

%The dual formulation~\eqref{eq:dual} established in Lemma~\ref{prop:dual} directly implies convexity and lower semicontinuity of $\Ekin$.

\begin{corollary}
\label{cor:kineticconvex}
For every $\eta>0$, $\Ekin$ is convex and lower semicontinuous
on $\mathcal C$. %, with convex effective domain.
\end{corollary}

\begin{proof}
For fixed $\Phi$, the expression under the supremum in~\eqref{eq:dual} is continuous and affine in $C$. The supremum of affine functions is convex, and supremum of continuous functions is lower semicontinuous.
\iffalse
Thus, for $C,D\in\mathcal C$
and $0<\theta<1$,
\begin{align*}
&\Ekin[\theta C+(1-\theta)D]\\
&=\frac{\eta+1}{\eta}\sup_{\sum_i\Phi_i=0}
\left[\theta\left\{\sum_iS_i\Phi_i-\frac1{\eta+1}
\sum_E\frac{C_{ij}}{L_{ij}^\eta}|\Phi_i-\Phi_j|^{\eta+1}\right\}\right.\\
&\hspace{24mm}\left.+(1-\theta)\left\{\sum_iS_i\Phi_i-\frac1{\eta+1}
\sum_E\frac{D_{ij}}{L_{ij}^\eta}|\Phi_i-\Phi_j|^{\eta+1}\right\}\right]\\
&\leq\theta \Ekin[C]+(1-\theta)\Ekin[D].
\end{align*}
\fi
\end{proof}

Based on Corollary \ref{cor:kineticconvex},
we classify the convexity of the total energy~\eqref{def:E}.

\begin{proposition} 
\label{prop:convexity}
For every $\eta>0$,
%the extended-valued functional $\Ekin$ is convex on $\mathcal C$.
the energy $\E=\E[C]$ given by \eqref{def:E} is convex for $\gamma\geq 1$ and strictly convex on its
effective domain for $\gamma>1$. For $0<\gamma<1$, $\E$ is not globally convex on $\mathcal C$.
\end{proposition}

\begin{proof}
Convexity of $\E$ for $\gamma\geq1$ follows from
Corollary~\ref{cor:kineticconvex} and convexity of the metabolic term \eqref{def:Emet}.
For $\gamma>1$, the latter is strictly convex, hence $\E$ is strictly convex on its effective domain.

For $0<\gamma<1$, fix any $C\in\mathcal C$ with $C_{ij}>0$ for all $(i,j)\in\Eset$. Consequently, there exists $P=P[C]\in\R^{|\Vset|}_0$ solving \eqref{eq:K}.
%Uniqueness of the normalized pressure 
A simple calculation then yields $P[tC]=t^{-1/\eta}P[C]$ % and $Q_{ij}[tC]=Q_{ij}[C]$
for all $t>0$, and, consequently,
$$\E[tC]=t^{-1/\eta}\Ekin[C] + t^\gamma \Emet[C].$$
It follows that
$$\frac{d^2}{dt^2}\E[tC]
%&=\frac{\eta+1}{\eta^2}t^{-1/\eta-2}\Ekin[C]+\gamma(\gamma-1)t^{\gamma-2}\Emet[C]\\
=t^{\gamma-2}\left[
\frac{\eta+1}{\eta^2}t^{-1/\eta-\gamma}\Ekin[C]
-\gamma(1-\gamma)\Emet[C]\right]<0
$$
for all sufficiently large $t$, which proves the nonconvexity of $\E=\E[C]$ for $0<\gamma<1$.
\end{proof}

%%%%%%%%%%%%%%%%%%%%%%%%%%%%%%%%%%%%%%
\subsection{Flux-based formulation}
\label{subsec:fluxbased}
For any $S\in\R^{|\Vset|}_0$ we introduce the set of admissible fluxes
\begin{equation*} %\label{def:A}
\mathcal Q_S :=\left\{Q\in\R^{|\Vset|\times|\Vset|}:\begin{array}{l}
Q_{ji}=-Q_{ij},\quad Q_{ij}=0\text{ if }(i,j)\notin E,\\
\displaystyle\sum_{j\in N(i)}Q_{ij}=S_i\text{ for all }i\in V
\end{array}\right\}.
\end{equation*}
Note that $\mathcal Q_S$ is closed and, due to \eqref{eq:Szero} and the connectedness of $G$, nonempty.

We now express the kinetic energy \eqref{def:Ekin} for a given matrix of conductivities $C\in\mathcal C$ in terms of a variational problem on $\mathcal Q_S$. 

\begin{lemma}
\label{lem:fluxminimum}
Let $S\in\R^{|\Vset|}_0$ and $C\in\mathcal C_S$.
Let $P=P[C]$ be a solution of \eqref{eq:K}. Then the matrix of induced fluxes $Q_{ij}[C]$ defined by \eqref{def:Qij} is the unique minimizer of the functional
\begin{equation} \label{def:F}
    \mathcal F_C[Q] := \sum_{(i,j)\in \Eset} L_{ij}
\frac{|Q_{ij}|^{(\eta+1)/\eta}}{C_{ij}^{1/\eta}},
\end{equation}
over $Q\in\mathcal Q_S$, where we use the convention \eqref{eq:convention}.

Moreover,
\begin{equation}\label{eq:fluxminimum}
\Ekin[C] = \min_{Q\in\mathcal Q_S} \mathcal F_C[Q].
\end{equation}
If $C\in\mathcal C\setminus\mathcal C_S$, both sides of \eqref{eq:fluxminimum} equal $+\infty$.
\end{lemma}

\begin{proof}
The strict convexity of the function
$x\mapsto |x|^{(\eta+1)/\eta}$ gives
\begin{equation}\label{eq:relconv}
|x|^{(\eta+1)/\eta}\geq |y|^{(\eta+1)/\eta}
+\frac{\eta+1}{\eta}|y|^{1/\eta-1}y(x-y),
\end{equation}
for all $x$, $y\in\R$ with equality only for $x=y$. %At $y=0$, the signed derivative is zero.
We recall that $Q_{ij}[C]$ denote the fluxes \eqref{def:Qij} induced by the pressures $P=P[C]$ solving \eqref{eq:K}.
Take any $Q\in\mathcal Q_S$ with $\mathcal F_C[Q]<\infty$, then \eqref{eq:relconv} and~\eqref{def:Qij} gives
\begin{align*}
&\sum_{(i,j)\in \Eset}L_{ij}
\frac{|Q_{ij}|^{(\eta+1)/\eta}}{C_{ij}^{1/\eta}}
-\Ekin[C]\\
&\quad\geq\frac{\eta+1}{\eta}\sum_{(i,j)\in E_C^+}
\frac{L_{ij}}{C_{ij}^{1/\eta}}
|Q_{ij}[C]|^{1/\eta-1}Q_{ij}[C](Q_{ij}-Q_{ij}[C])\\
&\quad=\frac{\eta+1}{\eta}\sum_{(i,j)\in E_C^+}
(P_i-P_j)(Q_{ij}-Q_{ij}[C])\\
&\quad=\frac{\eta+1}{\eta}\sum_iP_i
\sum_{j\in N(i)}(Q_{ij}-Q_{ij}[C])=0,
\end{align*}
with equality if and only if $Q=Q[C]$.
Strict convexity yields uniqueness of the minimizer in \eqref{eq:fluxminimum}.

Finally, if $C\notin\mathcal C_S$ and $\mathcal F_C[Q]<+\infty$ for some $Q\in\mathcal Q_S$, then $Q_{ij}=0$ on $\Eset_C^0$. Summing \eqref{eq:balance} over every connected component of $(\Vset,\Eset_C^+)$ then yields
the componentwise source balance, contradicting
$C\notin\mathcal C_S$.
Thus $\mathcal F_C[Q]=+\infty$ for every
$Q\in\mathcal Q_S$.
\end{proof}

Next, we show that minimization of \eqref{def:E} coupled to \eqref{eq:K} is equivalent to minimization of a relaxed functional over admissible fluxes.

\begin{lemma}\label{prop:reduction}
For every $\eta,\gamma>0$, we have
\begin{equation*}
\inf_{C\in\mathcal C} \E[C]
=\min_{Q\in\mathcal Q_S}\widehat\E[Q],
\end{equation*}
where
\begin{equation} \label{def:reducedenergy}
  \widehat\E[Q]
  :=\frac{1+\eta\gamma}{\eta\gamma}(\eta\nu)^{1/(1+\eta\gamma)} \sum_{(i,j)\in E}L_{ij}|Q_{ij}|^m,
  \qquad m:=\frac{\gamma(\eta+1)}{1+\eta\gamma}.
\end{equation}
Moreover, if $Q\in\R^{|\Vset|\times|\Vset|}$ is a global minimizer of $\widehat\E$ over $\mathcal Q_S$, then $C\in\mathcal C$ given by
\begin{equation}
C_{ij} := (\eta\nu)^{-\eta/(1+\eta\gamma)}
|Q_{ij}|^{(\eta+1)/(1+\eta\gamma)}
\label{eq:CofQ}
\end{equation}
is a global minimizer of $\E$ over $\mathcal C$
and induces the flux $Q$.
%satisfies \eqref{eq:K}.
Every global minimizer of $\E$ coupled to \eqref{eq:K} arises in this way.
\end{lemma}

\begin{proof}
By Lemma~\ref{lem:fluxminimum},
\begin{align}
\inf_{C\in\mathcal C} \E[C]
&=\inf_{C\in\mathcal C}\inf_{Q\in\mathcal Q_S}
\sum_{(i,j)\in\Eset} L_{ij}
\left(\frac{|Q_{ij}|^{(\eta+1)/\eta}}{C_{ij}^{1/\eta}}
+\frac\nu\gamma C_{ij}^{\gamma}\right)\notag\\
&=\inf_{Q\in\mathcal Q_S}\inf_{C\in\mathcal C}
\sum_{(i,j)\in E}L_{ij}
\left(\frac{|Q_{ij}|^{(\eta+1)/\eta}}{C_{ij}^{1/\eta}}
+\frac\nu\gamma C_{ij}^{\gamma}\right).
\label{eq:doubleinf}
\end{align}
%The two infima range over the same product set.
A simple calculation, using the derivative
\begin{equation}
\frac{\partial}{\partial C_{ij}}
\left(|Q_{ij}|^{(\eta+1)/\eta}C_{ij}^{-1/\eta}
+\frac\nu\gamma C_{ij}^{\gamma}\right)
 =C_{ij}^{-1-1/\eta}
\left(\nu C_{ij}^{\gamma+1/\eta}
-\frac1\eta|Q_{ij}|^{(\eta+1)/\eta}\right),
\label{eq:edge-derivative}
\end{equation}
shows that for a fixed $Q\in\mathcal Q_S$
%$Q\in\R^{|\Vset|\times|\Vset|}$ 
the inner infimum in \eqref{eq:doubleinf} is attained at $C\in\mathcal C$ given by \eqref{eq:CofQ}.
Using the identity
$-\eta\gamma/(1+\eta\gamma)=1/(1+\eta\gamma)-1$
we then have
\begin{equation*}
\frac{|Q_{ij}|^{(\eta+1)/\eta}}{C_{ij}^{1/\eta}}
=(\eta\nu)^{1/(1+\eta\gamma)}
|Q_{ij}|^{\gamma(\eta+1)/(1+\eta\gamma)},
\end{equation*}
and
\begin{equation*}
\frac\nu\gamma C_{ij}^{\gamma}
=\frac1{\eta\gamma}(\eta\nu)^{1/(1+\eta\gamma)}
|Q_{ij}|^{\gamma(\eta+1)/(1+\eta\gamma)},
\end{equation*}
which proves~\eqref{def:reducedenergy}.

Since $m>0$, the function $\widehat\E$ is continuous and coercive on the closed, nonempty $\mathcal Q_S$. It therefore attains its minimum on this set.
Given a minimizing $Q\in\R^{|\Vset|\times|\Vset|}$, define $C$ by~\eqref{eq:CofQ}. Then we have
\begin{equation} \label{eq:chain}
\inf_{\widetilde C\in\mathcal C} \E[\widetilde C]
\leq \E[C]
\leq \sum_{(i,j)\in\Eset} L_{ij}
\left(\frac{|Q_{ij}|^{(\eta+1)/\eta}}{C_{ij}^{1/\eta}}
+\frac\nu\gamma C_{ij}^{\gamma}\right)
=\inf_{\widetilde C\in\mathcal C} \E[\widetilde C],
\end{equation}
where we used \eqref{eq:fluxminimum} for the second inequality, and the last equality holds by the construction of $Q$ and $C$. Therefore, $C$ is a global minimizer of $\E$ over $\mathcal C$.
Equality in \eqref{eq:chain} shows that the selected flux $Q$ minimizes $\mathcal F_C$ over $\mathcal Q_S$. By uniqueness in Lemma~\ref{lem:fluxminimum}, it follows that $Q=Q[C]$.

Finally, if $C\in\mathcal C$ minimizes $\E$ over $\mathcal C$, then it attains, together with $Q=Q[C]$, the joint infimum in \eqref{eq:doubleinf}.
Edgewise uniqueness then gives~\eqref{eq:CofQ} and the fact that $Q$ minimizes $\widehat\E$ over $\mathcal Q_S$.
\end{proof}

We now prove an analogue of Lemma \ref{prop:reduction} for local minima of the respective functionals.

\begin{lemma}
\label{lem:localreduction}
Let $C\in\mathcal C_S$ be a local minimizer of $\E$, and let $Q=Q[C]$ given by \eqref{def:Qij}--\eqref{eq:K}. Then~\eqref{eq:CofQ} holds for every $(i,j)\in\Eset$, and $Q$ is a local minimizer of
$\widehat\E$, given by \eqref{def:reducedenergy}, on $\mathcal Q_S$. Moreover, for every $(i,j)\in\Eset$,
\begin{equation}
C_{ij}>0\quad\mbox{ if and only if}\quad Q_{ij}\ne0.
\label{eq:supportidentity}
\end{equation}
\end{lemma}

\begin{proof}
For all $\widetilde{C}\in\mathcal C$ sufficiently close to $C$, %and every $\widetilde{Q} \in \mathcal Q_S$,
Lemma~\ref{lem:fluxminimum} gives 
\begin{equation}
\E[C]\leq \E[\widetilde C]
\leq\sum_{(i,j)\in\Eset} L_{ij}
\left(\frac{|Q_{ij}|^{(\eta+1)/\eta}}
{\widetilde C_{ij}^{1/\eta}}
+\frac\nu\gamma\widetilde C_{ij}^{\gamma}\right),
\label{eq:localjoint}
\end{equation}
with equality when $\widetilde{C} = C$.
Let us assume that there exists $(\tilde{\imath},\tilde{\jmath})\in\Eset$ such that $C_{\tilde{\imath}\tilde{\jmath}}>0$ but $Q_{\tilde{\imath}\tilde{\jmath}}=0$. We then define
\begin{equation*}
    \widetilde{C}_{\tilde{\imath}\tilde{\jmath}}:=C_{\tilde{\imath}\tilde{\jmath}}-\eps,\qquad\mbox{and } \widetilde{C}_{ij}:=C_{ij} \mbox{ for all } (i,j)\in\Eset,\, (i,j)\neq(\tilde{\imath}\tilde{\jmath}).
\end{equation*}
Obviously, for $\eps>0$ small enough, we have
\begin{equation*}
    \E[C] - \sum_{(i,j)\in\Eset} L_{ij}
\left(\frac{|Q_{ij}|^{(\eta+1)/\eta}}
{\widetilde C_{ij}^{1/\eta}}
+\frac\nu\gamma\widetilde C_{ij}^{\gamma}\right)
 = L_{\tilde{\imath}\tilde{\jmath}} \frac\nu\gamma \left( C_{\tilde{\imath}\tilde{\jmath}}^\gamma - \left( C_{\tilde{\imath}\tilde{\jmath}} - \eps\right)^\gamma \right) > 0,
\end{equation*}
which is a contradiction to \eqref{eq:localjoint}.
Consequently, $Q_{ij}=0$ implies $C_{ij}=0$.
On the other hand, if $C_{ij}=0$, finiteness of the energy enforces $Q_{ij}=0$. Consequently, \eqref{eq:supportidentity} follows.

Identity \eqref{eq:CofQ} follows from stationarity, using again the formula for the derivative~\eqref{eq:edge-derivative}. 
Finally, for $\widetilde Q\in\mathcal Q_S$ sufficiently close to $Q$, choose
\[
\widetilde C_{ij}=(\eta\nu)^{-\eta/(1+\eta\gamma)}
|\widetilde Q_{ij}|^{(\eta+1)/(1+\eta\gamma)}.
\]
By continuity, $\widetilde C$ is close to $C$. Therefore, by \eqref{eq:CofQ},
\[
\widehat\E[\widetilde Q]
\geq \E[\widetilde C]
\geq \E[C]=\widehat\E[Q],
\]
which proves that $Q$ is a local minimizer of $\widehat\E$.
\end{proof}

%%%%%%%%%%%%%%%%%%%%%%%%%%%%%%%%%%%%%%%%%%%%%%%%%%%%%%%%%%%%
\subsection{Regularity and characterization of subdifferentials}
\label{subsec:subdif}
For any $P\in\mathcal P(C)$ we introduce the shorthand notation
\begin{equation} \label{def:bij}
 b_{ij}(P):=\frac{|P_i-P_j|^{\eta+1}}{\eta L_{ij}^{\eta}}.
\end{equation}
By Lemma~\ref{lem:pressure}, $b_{ij}(P)$ is independent of the choice of $P\in\mathcal P(C)$ for every $(i,j)\in E_C^+$.
Moreover, for any $C\in\mathcal C_S$ and $P\in\mathcal P(C)$,
evaluating the supremum in \eqref{eq:dual} at $P$
yields the supporting inequality
\begin{equation}\label{eq:gf-support}
 \Ekin[D]\geq \Ekin[C]
 -\sum_{(i,j)\in\Eset}b_{ij}(P)(D_{ij}-C_{ij})
 \qquad\mbox{for all } D\in\mathcal C.
\end{equation}

\begin{lemma}\label{lem:gf-regularity}
For every $C\in\mathcal C_S$, the restriction of $\E$ to the set $F_C:=\left\{D\in\mathcal C:\,\Eset_D^+=\Eset_C^+\right\}$
%the relative interior of the face of $\mathcal C$ corresponding to $E_C^+$
is continuously
differentiable, with
\begin{equation}\label{eq:gf-face-gradient}
 \frac{\partial\E}{\partial C_{ij}}[C]
 =\nu L_{ij}C_{ij}^{\gamma-1}-b_{ij}(P),
 \qquad (i,j)\in E_C^+,\quad P\in\mathcal P(C).
\end{equation}
Moreover, for any sequence $C^n\to C$ as $n\to\infty$ with $\E[C^n],\E[C]<\infty$ we have
$\E[C^n]\to\E[C]$.
\end{lemma}

\begin{proof}
Fix $C\in\mathcal C_S$. %with $\Eset_C^+ \neq\emptyset$
For $D\in F_C$, let $P_D$ denote the solution of \eqref{eq:K}. We can choose $P_D$ such that it has zero mean
on every connected component of $(V,\Eset_C^+)$.
This solution is unique by Lemma~\ref{lem:pressure}.

We first verify that $P_D\to P_C$ as $D\to C$ within $F_C$.
The positive conductivities are bounded below uniformly for $D$ sufficiently close to $C$. Consequently, the functional $\mathcal J_D$, defined by \eqref{eq:pressurepotential} with $C$ replaced by $D$, is uniformly coercive on the subspace of pressures with zero mean on each component.
Since $\mathcal J_D[P_D]\leq\mathcal J_D[0]=0$,
the pressures $P_D$ are uniformly bounded.
Any accumulation point as $D\to C$ satisfies \eqref{eq:K} with conductivity $C$.
Uniqueness of the solution, again chosen such that it has zero mean on every connected component of $(V,\Eset_C^+)$, then gives $P_D\to P_C$.

Evaluating the supremum in \eqref{eq:dual} for conductivity $D$ at $P_C$, and for conductivity $C$ at $P_D$, gives, respectively,
\begin{align*}
 \Ekin[D]
 &\geq \Ekin[C]
       -\sum_{(i,j)\in\Eset_C^+}
          b_{ij}(P_C)(D_{ij}-C_{ij}),\\
 \Ekin[C]
 &\geq \Ekin[D]
       +\sum_{(i,j)\in\Eset_C^+}
          b_{ij}(P_D)(D_{ij}-C_{ij}).
\end{align*}
Writing $b_{\Eset_C^+}(P):=(b_{ij}(P))_{(i,j)\in \Eset_C^+}$, we obtain
\begin{align*}
 0 &\leq \Ekin[D]-\Ekin[C]
       + \sum_{(i,j)\in \Eset_C^+}
          b_{ij}(P_C)(D_{ij}-C_{ij})\\
 &\leq
 \bigl\|b_{\Eset_C^+}(P_C)-b_{\Eset_C^+}(P_D)\bigr\|\,\|D-C\|
 =o(\|D-C\|),
\end{align*}
where the norms are Euclidean norms on $\Eset_C^+$.
Thus $\Ekin$ is differentiable on $F_C$, with
\[
 \nabla_{\Eset_C^+}\Ekin[C]  =-b_{\Eset_C^+}(P_C).
\]
The continuity of the normalized pressures implies
continuity of this gradient.
Adding the derivatives of $\Emet$ with respect to the active conductivities gives \eqref{eq:gf-face-gradient}.

Finally, let $C^n\to C$ with
$\E[C^n],\E[C]<\infty$.
For all sufficiently large $n$, one has $C^n_{ij}>0$
on $E_C^+$.
The flux $Q[C]$ vanishes outside $E_C^+$ and can
therefore be used as a competitor in \eqref{eq:fluxminimum}, which gives
\begin{equation*}
 \limsup_{n\to\infty}\Ekin[C^n]
 \leq
 \lim_{n\to\infty}
 \sum_{(i,j)\in E_C^+}
 L_{ij}\frac{|Q_{ij}[C]|^{(\eta+1)/\eta}}
              {(C^n_{ij})^{1/\eta}}
 =\Ekin[C].
\end{equation*}
Together with the lower semicontinuity of $\Ekin$ established in Corollary~\ref{cor:kineticconvex}, this proves that $\Ekin[C^n]\to\Ekin[C]$ as $n\to\infty$.
Continuity of the metabolic term then gives
$\E[C^n]\to\E[C]$.
\end{proof}

\begin{lemma}\label{lem:gf-subgradient_conv}
Let $C\in\mathcal C$ with $\E[C]<\infty$
and $\gamma\geq1$. Then $\partial\E(C) \neq\emptyset$ and $\xi\in\partial\E(C)$ if and only if
\begin{equation}\label{eq:gf-subgradient}
 \begin{cases}
  \xi_{ij} = \nu L_{ij}C_{ij}^{\gamma-1} -b_{ij}(P),&(i,j)\in E_C^+,\\
 \xi_{ij}\leq \nu L_{ij}\mathbf1_{\{\gamma=1\}}-b_{ij}(P),
& (i,j)\in E_C^0,
 \end{cases}
 \quad\text{for some }P\in\mathcal P(C).
\end{equation}
\end{lemma}

\begin{proof}
We first prove sufficiency of \eqref{eq:gf-subgradient}.
Let $\xi$ satisfy \eqref{eq:gf-subgradient} for some
$P\in\mathcal P(C)$.
Using the supporting inequality \eqref{eq:gf-support}
and convexity of the metabolic term for $\gamma\geq1$,
we obtain, for every $D\in\mathcal C$,
\begin{align}
 \E[D]-\E[C]
 \geq{}&
 \sum_{(i,j)\in\Eset_C^+}
 \bigl(\nu L_{ij}C_{ij}^{\gamma-1}-b_{ij}(P)\bigr)
 (D_{ij}-C_{ij}) \notag\\
 &+\sum_{(i,j)\in\Eset_C^0}
 \bigl(\nu L_{ij}\mathbf1_{\{\gamma=1\}}-b_{ij}(P)\bigr)
 D_{ij} \notag\\
 \geq{}&\langle\xi,D-C\rangle,
 \label{eq:subgrad}
\end{align}
where the last inequality follows from
\eqref{eq:gf-subgradient} and nonnegativity of $D_{ij}$
on $\Eset_C^0$.
For $D\notin\mathcal C$, the subgradient inequality in \eqref{eq:subgrad} holds
trivially since $\E[D]=+\infty$.
Thus $\xi\in\partial\E(C)$.
Moreover, choosing any $P\in\mathcal P(C)$, which is
nonempty by Lemma~\ref{lem:pressure}, and taking equality
in both lines of \eqref{eq:gf-subgradient} proves that
$\partial\E(C)\neq\emptyset$.

To prove necessity, let $\xi\in\partial\E(C)$ and write
$Q^*:=Q[C]$.
We choose an orientation of each edge, thereby identifying
both the conductivities and the antisymmetric fluxes
with vectors in $\R^{|\Eset|}$.
For every $(i,j)\in\Eset$, define
\begin{equation*}
 f_{ij}(c,q):=
 \begin{cases}
 L_{ij}|q|^{(\eta+1)/\eta}c^{-1/\eta}
 +\dfrac{\nu}{\gamma}L_{ij}c^\gamma,
 &c>0,\\[1ex]
 0,&(c,q)=(0,0),\\
 +\infty,&\text{otherwise}.
 \end{cases}
\end{equation*}
The kinetic term is the perspective
$cL_{ij}|q/c|^{(\eta+1)/\eta}$ of the convex function
$s\mapsto L_{ij}|s|^{(\eta+1)/\eta}$, and is therefore
jointly convex in $(c,q)$ for $c>0$;
see \cite[Section~3.2.6]{BoydVandenberghe}.
Since $(\eta+1)/\eta>1$, its extension by zero at
$(0,0)$ and by $+\infty$ at the remaining points with
$c\leq0$ is its lower semicontinuous convex extension.
Adding the convex metabolic term shows that $f_{ij}$
is lower semicontinuous and jointly convex for
$\gamma\geq1$.

By Lemma~\ref{lem:fluxminimum}, we have
\begin{equation*}
 \E[D]=\min_{Q\in\mathcal Q_S}
 \sum_{(i,j)\in\Eset}f_{ij}(D_{ij},Q_{ij}).
\end{equation*}
Consequently, defining the jointly convex functional
\begin{equation*}
 \mathcal J_\xi[D,Q]
 :=
 \sum_{(i,j)\in\Eset}f_{ij}(D_{ij},Q_{ij})
 -\langle\xi,D\rangle,
\end{equation*}
the subgradient inequality gives
\begin{equation*}
 \mathcal J_\xi[D,Q]
 \geq \E[D]-\langle\xi,D\rangle
 \geq \E[C]-\langle\xi,C\rangle
 =\mathcal J_\xi[C,Q^*]
\end{equation*}
for every $D\in\mathcal C$ and $Q\in\mathcal Q_S$.
Hence $(C,Q^*)$ minimizes $\mathcal J_\xi$ subject
to the affine constraints \eqref{eq:balance}.

The pair $(D,Q)$ with $D_{ij}=1$ on every edge and
$Q=Q^*$ satisfies the constraints \eqref{eq:balance}
and belongs to the interior of the effective domain
of $\mathcal J_\xi$.
Thus Slater's condition holds and, by
\cite[Sections~5.2.3 and 5.5.2]{BoydVandenberghe},
there exists a multiplier, written for convenience as $-\frac{\eta+1}{\eta}P$ with $P\in\R^{|\Vset|}$, such that
$(C,Q^*)$ minimizes the Lagrangian
\begin{equation*}
 \mathcal L_\xi[D,Q;P]
 :=
 \mathcal J_\xi[D,Q]
 -\frac{\eta+1}{\eta}
 \sum_{i\in\Vset}P_i
 \left(\sum_{j\in N(i)}Q_{ij}-S_i\right)
\end{equation*}
over all $(D,Q)$.
Using the antisymmetry of the fluxes, we obtain
\begin{align*}
 \mathcal L_\xi[D,Q;P]
 ={}&
 \sum_{(i,j)\in\Eset}
 \left(
 f_{ij}(D_{ij},Q_{ij})-\xi_{ij}D_{ij}
 -\frac{\eta+1}{\eta}(P_i-P_j)Q_{ij}
 \right)\\
 &+\frac{\eta+1}{\eta}\sum_{i\in\Vset}P_iS_i.
\end{align*}
Consequently, each pair $(C_{ij},Q_{ij}^*)$ minimizes the function
\begin{equation}\label{eq:edgewise}
 (c,q)\mapsto
 f_{ij}(c,q)-\xi_{ij}c
 -\frac{\eta+1}{\eta}(P_i-P_j)q
\end{equation}
over $(c,q)\in\R^2$.
After subtracting the mean of $P$, we may assume
$P\in\R^{|\Vset|}_0$.

For fixed $c>0$, differentiation of \eqref{eq:edgewise}
with respect to $q$ gives its unique minimizing flux
\begin{equation*}
 q=\frac{c}{L_{ij}^{\eta}}
 |P_i-P_j|^{\eta-1}(P_i-P_j).
\end{equation*}
For $c=0$, the only flux yielding a finite value is
$q=0$, which is also consistent with this formula.
Since $(C_{ij},Q_{ij}^*)$ minimizes
\eqref{eq:edgewise}, we therefore have
\begin{equation*}
 Q_{ij}^*=
 \frac{C_{ij}}{L_{ij}^{\eta}}
 |P_i-P_j|^{\eta-1}(P_i-P_j)
 \qquad\text{for every }(i,j)\in\Eset.
\end{equation*}
Together with the balance equations \eqref{eq:balance}
satisfied by $Q^*$, this gives \eqref{eq:K}, and hence
$P\in\mathcal P(C)$.

Substituting the minimizing flux into
\eqref{eq:edgewise} and recalling \eqref{def:bij},
we conclude that
\begin{equation*}
 \min_{q\in\R}
 \left\{
 f_{ij}(c,q)-\xi_{ij}c
 -\frac{\eta+1}{\eta}(P_i-P_j)q
 \right\}
 =
 \frac{\nu}{\gamma}L_{ij}c^\gamma
 -\bigl(\xi_{ij}+b_{ij}(P)\bigr)c
\end{equation*}
for every $c\geq0$.
Consequently, $C_{ij}$ minimizes the scalar convex
function
\begin{equation*}
 c\mapsto
 \frac{\nu}{\gamma}L_{ij}c^\gamma
 -\bigl(\xi_{ij}+b_{ij}(P)\bigr)c
 \qquad\text{over }c\geq0.
\end{equation*}
If $(i,j)\in\Eset_C^+$, the derivative of this
function at $c=C_{ij}$ must vanish, giving
\begin{equation*}
 \xi_{ij}=
 \nu L_{ij}C_{ij}^{\gamma-1}-b_{ij}(P).
\end{equation*}
If $(i,j)\in\Eset_C^0$, its right derivative at
$c=0$ must be nonnegative, giving
\begin{equation*}
 \nu L_{ij}\mathbf1_{\{\gamma=1\}}
 -\xi_{ij}-b_{ij}(P)\geq0.
\end{equation*}
This establishes \eqref{eq:gf-subgradient}.
\end{proof}

\begin{lemma}\label{lem:gf-subgradient_nonconv}
Let $C\in\mathcal C$ with $\E[C]<\infty$
and $0<\gamma<1$. Then, for any $P\in\mathcal P(C)$,
\begin{equation}\label{eq:gf-frechet}
 \partial_F\E(C)=
 \left\{\xi\in \mathbb R^{|\Eset|}:
 \begin{array}{ll}
  \xi_{ij}=\nu L_{ij}C_{ij}^{\gamma-1}-b_{ij}(P),
       &(i,j)\in E_C^+,\\
  \xi_{ij}\in\mathbb R,&(i,j)\in E_C^0
 \end{array}\right\}.
\end{equation}
\end{lemma}

\begin{proof}
Fix $P\in\mathcal P(C)$.
If $\xi\in\partial_F\E(C)$, then
Lemma~\ref{lem:gf-regularity} directly implies
\begin{equation*}
 \xi_{ij}
 =\nu L_{ij}C_{ij}^{\gamma-1}-b_{ij}(P)
 \qquad \mbox{for all } (i,j)\in\Eset_C^+.
\end{equation*}

Conversely, let $\xi$ be an element of the set on the right-hand side of \eqref{eq:gf-frechet}.
For $D\in\mathcal C$ sufficiently close to $C$, we have $D_{ij}>0$ for all $(i,j)\in \Eset_C^+$.
Then \eqref{eq:gf-support}, combined with Taylor's theorem for the metabolic terms, gives
\begin{align}
 \E[D]-\E[C]-\langle\xi,D-C\rangle
 \geq{}&
 -K\|D-C\|^2 \notag\\
 &+\sum_{(i,j)\in\Eset_C^0}
 \left(
   \frac{\nu}{\gamma}L_{ij}D_{ij}^{\gamma}
   -(b_{ij}(P)+\xi_{ij})D_{ij}
 \right)
 \label{eq:delta}
\end{align}
for some constant $K\geq0$ depending only on $C$, and all nearby $D$ with $\E[D]<+\infty$.
Since $0<\gamma<1$, there exists $\delta>0$ such that for all $(i,j)\in\Eset_C^0$,
\begin{equation*}
    \frac{\nu}{\gamma}L_{ij}D_{ij}^{\gamma}
   -(b_{ij}(P)+\xi_{ij})D_{ij} \geq 0
   \qquad\mbox{for all } 0 < D_{ij} < \delta.
\end{equation*}
Consequently, the sum in \eqref{eq:delta} is nonnegative for all $\|D-C\| < \delta$. 
%$\|D-C\|_\infty < \delta$.
Therefore,
\begin{equation*}
 \liminf_{\substack{D\to C\\D\neq C}}
 \frac{\E[D]-\E[C]-\langle\xi,D-C\rangle}{\|D-C\|}
 \geq0.
\end{equation*}
Obviously, the same holds for any $D\in\mathcal C$
with $\E[D]=+\infty$.
We thus conclude that $\xi\in\partial_F\E(C)$.
\end{proof}

%%%%%%%%%%%%%%%%%%%%%%%%%%%%%%
\section{Proofs of the main theorems}\label{sec:proofs}

\subsection{Proof of Theorem \ref{thm:main1}}
\begin{proof}
By Corollary~\ref{cor:kineticconvex}, continuity of
$\Emet$ and Proposition~\ref{prop:convexity}, the
functional $\E$ is lower semicontinuous and strictly convex on its effective domain.
Moreover, it is proper, since every conductivity
which is positive on all edges belongs to
$\mathcal C_S$ by \eqref{def:CS}.
The coercivity
\begin{equation*}
 \E[C]\geq\frac{\nu}{\gamma}
 \sum_{(i,j)\in\Eset}L_{ij}C_{ij}^{\gamma}
\end{equation*}
implies that it admits a unique minimizer $C\in\mathcal C$.

The optimality condition
$0\in\partial\E(C)$ and
Lemma~\ref{lem:gf-subgradient_conv} provide
$P\in\mathcal P(C)$ such that
\begin{equation*}
 b_{ij}(P)
 =\nu L_{ij} C_{ij}^{\gamma-1}
 \quad\text{on }\Eset_C^+,
 \qquad
 b_{ij}(P) \leq 0
 \quad\text{on }\Eset_C^0,
\end{equation*}
with $b_{ij}$ given by \eqref{def:bij}.
Since $b_{ij}\geq0$, the second condition gives
$b_{ij}(P)=0$ for $(i,j)\in\Eset_C^0$.
Consequently,
\begin{equation*}
 |P_i-P_j|^{\eta+1}
 = \eta\nu L_{ij}^{\eta+1} C_{ij}^{\gamma-1}
 \qquad\text{for every }(i,j)\in\Eset,
\end{equation*}
which proves \eqref{eq:PofC}.

This pressure $P$ is unique among the elements of
$\mathcal P(C)$ satisfying \eqref{eq:PofC}.
Indeed, two such pressures have identical differences on $\Eset_C^+$ by Lemma~\ref{lem:pressure}, and both have zero differences on $\Eset_C^0$.
Their difference is therefore constant on the connected graph $G$, and since both have zero mean, they are identical.

Inserting \eqref{eq:PofC} into \eqref{def:Qij} gives
\begin{equation*}
 Q_{ij}[C]
 = \omega_{ij} |P_i-P_j|^{p-2} (P_i-P_j),
\end{equation*}
with $p$ and $\omega_{ij}$ as in \eqref{eq:pweights}.
The local mass balance \eqref{eq:balance} then gives \eqref{eq:activeplap}.

\medskip
\noindent\textbf{Construction of the global gradient flow.}
To construct the gradient flow \eqref{eq:gf-convex}, we note that $\E$ being proper, lower semicontinuous and convex, Rockafellar's theorem
\cite[Theorem~A]{Rockafellar:1970} implies that
its subdifferential $\partial\E$ is maximal monotone.
Moreover, Lemma~\ref{lem:gf-subgradient_conv} gives
$C^0\in\operatorname{dom}\partial\E$ whenever
$\E[C^0]<\infty$.
The Br\'ezis--K\=omura theory therefore yields the unique global solution of \eqref{eq:gf-convex} with $C(0)=C^0$, satisfying
\begin{equation*}
 C\in C([0,\infty);\mathcal C)
 \cap H^1_{\mathrm{loc}}([0,\infty);\mathcal C),
 \qquad
 \dot C(t)=-(\partial\E(C(t)))^\circ
 \quad\text{for almost every }t>0,
\end{equation*}
together with the energy identity
\eqref{eq:gf-dissipation}; see
\cite[Theorem~1 and Propositions~2--3]{Brezis:1971}.
In particular, $\E(C(t)) < \infty$ for every $t\geq0$, so the nonlinear Kirchhoff system \eqref{eq:K} remains solvable.

To derive \eqref{eq:gf-superlinear},
fix any $C$ with $\E[C]<\infty$.
By Lemma~\ref{lem:gf-subgradient_conv}, every
$\xi\in\partial\E(C)$ has active coordinates
\begin{equation}  \label{eq:actcoord}
 \xi_{ij}= \nu L_{ij}C_{ij}^{\gamma-1}-b_{ij}(P)
 \qquad\mbox{for } (i,j)\in\Eset_C^+,
\end{equation}
which are independent of the choice of
$P\in\mathcal P(C)$.
On the inactive edges, its coordinates satisfy
\begin{equation*}
 \xi_{ij}\leq-b_{ij}(P)\leq0
 \qquad\mbox{for } (i,j)\in \Eset_C^0,
\end{equation*}
for some $P\in\mathcal P(C)$.
The nonempty closed convex set $\partial\E(C)$ has
a unique element $\xi^\circ$ of minimum norm.
Choose $P^*\in\mathcal P(C)$ representing $\xi^\circ$ in \eqref{eq:gf-subgradient}.
Obviously,
\begin{equation*}
 \xi^\circ_{ij} = -b_{ij}(P^*)
 \qquad\text{for }(i,j)\in\Eset_C^0.
\end{equation*}
For every $P\in\mathcal P(C)$, the vector with coordinates given by \eqref{eq:actcoord} on $\Eset_C^+$ and $-b_{ij}(P)$ on $\Eset_C^0$ also belongs to $\partial\E(C)$.
Minimality of $\xi^\circ$ then implies that $P^*$
attains the minimum of
\begin{equation}  \label{eq:objective}
 \sum_{(i,j)\in\Eset_C^0}b_{ij}(P)^2
 =
 \frac1{\eta^2}
 \sum_{(i,j)\in\Eset_C^0}
 L_{ij}^{-2\eta}|P_i-P_j|^{2(\eta+1)}
\end{equation}
over $\mathcal P(C)$.
This proves existence of a minimizing pressure in
\eqref{eq:gf-pressure-superlinear}. 
On $\mathcal P(C)$, pressure differences on edges in $\Eset_C^+$ are fixed.
Adding their constant contributions turns \eqref{eq:objective} into
\[
  \frac1{\eta^2} \sum_{(i,j)\in\Eset}L_{ij}^{-2\eta} |P_i-P_j|^{2(\eta+1)}.
\]
Since $G$ is connected, this functional is strictly convex in $P\in\R_0^{|\Vset|}$, which implies
strict convexity of the objective in
\eqref{eq:gf-pressure-superlinear} on $\mathcal P(C)$. Hence its minimizer $P^*$ is unique.
%Indeed, recall from Lemma~\ref{lem:pressure} that $\mathcal P(C)$ is affine and that the difference of any two of its elements is constant on each connected component of $(V,\Eset_C^+)$. Let $P,R\in\mathcal P(C)$ be distinct and set $h:=P-R$. Because $h$ has zero mean, it cannot be constant on all vertices. Connectedness of $G$ therefore gives an edge with $h_i-h_j\neq0$. This edge belongs to $\Eset_C^0$, since $h_i-h_j=0$ on $\Eset_C^+$. Thus the pressure differences of $P$ and $R$ differ on at least one inactive edge.

Finally, $\gamma>1$ implies $C_{ij}^{\gamma-1}=0$
on $\Eset_C^0$, so the preceding characterization gives
\begin{equation*}
 (\partial\E(C))^\circ_{ij}
 =
 \nu L_{ij}C_{ij}^{\gamma-1}-b_{ij}(P^*)
 \qquad\text{for every }(i,j)\in\Eset.
\end{equation*}
Substitution into \eqref{eq:gf-convex} yields \eqref{eq:gf-superlinear}, with the uniquely selected pressure \eqref{eq:gf-pressure-superlinear}.
\end{proof}

\subsection{Proof of Theorem \ref{thm:main2}}
\begin{proof}
By Proposition~\ref{prop:convexity},
Corollary~\ref{cor:kineticconvex}, and continuity of $\Emet$, the functional $\E$ is convex and lower
semicontinuous for $\gamma=1$.
Consequently, the set $M$ of its global minimizers is a closed and convex subset of $\mathcal{C}$. Moreover, it is nonempty due to the coercivity
\begin{equation*}
    \E[C] \geq \Emet[C] = \frac{\nu}{\gamma} \sum_{(i,j)\in\Eset} L_{ij} C_{ij}.
\end{equation*}

We now characterize the extremal points of $M$.
By Lemma~\ref{prop:reduction}, the minimizing fluxes correspond to the minimizers of
\begin{equation} \label{eq:affine}
     Q\mapsto\sum_{(i,j)\in\Eset}L_{ij}|Q_{ij}|
 \qquad\text{over }\mathcal Q_S.
\end{equation}
Suppose that the support of a minimizing flux $Q$
contains a cycle. Adding a sufficiently small positive or negative circular flux along this cycle preserves conservation and the signs of the active fluxes. The energy \eqref{eq:affine} is affine along these perturbations, therefore, by minimality of $Q$, must be constant.
Since $C_{ij}=(\eta\nu)^{-\eta/(\eta+1)}|Q_{ij}|$,
the corresponding conductivity perturbations express $C$ as the midpoint of two distinct minimizers. Hence $C$ is not an extremal point of $M$. We conclude that all extremal points of $M$ are acyclic.

Conversely, let $C\in M$ be acyclic and suppose
that $C=\lambda C^1+(1-\lambda)C^2$ for some
$C^1,C^2\in M$ and $\lambda\in(0,1)$.
By nonnegativity, both $C^1$ and $C^2$ are supported on $\Eset_C^+$.
The uniqueness of the conserved flux on an acyclic graph, together with \eqref{eq:CofQ}, then gives
$C^1=C^2=C$. Therefore, any acyclic element of $M$ is its extremal point.

To establish \eqref{eq:P1}, take any $C\in M$. The optimality condition $0\in\partial\E(C)$ and
Lemma~\ref{lem:gf-subgradient_conv} provide
$P\in\mathcal P(C)$ such that
\[
 b_{ij}(P)=\nu L_{ij}
 \quad\text{on }\Eset_C^+,
 \qquad
 b_{ij}(P)\leq\nu L_{ij}
 \quad\text{on }\Eset_C^0,
\]
which, by \eqref{def:bij}, gives \eqref{eq:P1}.

\medskip
\noindent\textbf{Construction of the global gradient flow.}
The same maximal-monotone argument as in the proof
of Theorem~\ref{thm:main1} gives, for every initial
datum $C^0$ with $\E[C^0]<\infty$, a unique global
solution of \eqref{eq:gf-convex}, with the stated regularity and energy identity
\eqref{eq:gf-dissipation}; see
\cite[Theorem~1 and Propositions~2--3]{Brezis:1971}. It remains to characterize the gradient flow explicitly, i.e., to prove \eqref{eq:gf-pressure-linear}.

Fix $C\in\mathcal C$ with $\E[C]<\infty$.
The nonempty closed convex set $\partial\E(C)$ has
a unique element $\xi^\circ$ of minimum Euclidean norm.
By Lemma~\ref{lem:gf-subgradient_conv}, there exists $P^*\in\mathcal P(C)$ representing $\xi^\circ$ in \eqref{eq:gf-subgradient}.
The minimality of $\xi^\circ$ together with \eqref{eq:gf-subgradient} then implies
\[
 \xi_{ij}^\circ = \min\{0,\nu L_{ij}-b_{ij}(P^*)\}
 =-[b_{ij}(P^*)-\nu L_{ij}]_+
 \qquad\mbox{for all } (i,j)\in\Eset_C^0.
\]
Consequently,
\begin{equation}  \label{eq:xicirc}
\xi^\circ_{ij} =
 \begin{cases}
  \nu L_{ij}-b_{ij}(P^*),
       &(i,j)\in\Eset_C^+,\\
  -[b_{ij}(P^*)-\nu L_{ij}]_+,
       &(i,j)\in\Eset_C^0.
 \end{cases}
\end{equation}
For every $P\in\mathcal P(C)$, the vector $\xi$ obtained by replacing $P^*$ with $P$ in the above formula also belongs to $\partial\E(C)$, again by
Lemma~\ref{lem:gf-subgradient_conv}.
For $(i,j)\in\Eset_C^+$ the values $\xi_{ij}$
are independent of the choice of $P\in\mathcal P(C)$ by Lemma~\ref{lem:pressure}, since any two pressures in $\mathcal P(C)$ differ only by additive constants on the connected components of $(\Vset,\Eset_C^+)$.
Minimality of $\xi^\circ$ therefore implies
\[
 P^*\in\operatorname*{argmin}_{P\in\mathcal P(C)}
 \sum_{(i,j)\in\Eset_C^0}
       [b_{ij}(P)-\nu L_{ij}]_+^2.
\]
This proves both the existence of a minimizing pressure
and the characterization
\eqref{eq:gf-pressure-linear}.

Conversely, every pressure minimizing \eqref{eq:gf-pressure-linear} produces a subgradient with the same norm as $\xi^\circ$.
Uniqueness of the minimum-norm element of
$\partial\E(C)$ therefore shows that all such pressures produce the same subgradient, even though the minimizing pressure itself need not be unique.

Finally, substituting \eqref{eq:xicirc} into \eqref{eq:gf-convex}, using
\eqref{def:bij}, gives \eqref{eq:gf-linear}.
\end{proof}

\subsection{Proof of Theorem \ref{thm:main3}}
\begin{proof}
The acyclic property of every local minimizer of \eqref{def:E} constrained by \eqref{eq:K} is established by a straightforward modification of the proof of \cite[Theorem 2.1]{BHMR:2019};
we give its main idea here for completeness.
By Lemma~\ref{lem:localreduction}, a local minimizer $C\in\mathcal C_S$ of $\E$ induces a local minimizer $Q=Q[C]$ of $\widehat\E$, defined in \eqref{def:reducedenergy}, with the same support $\Eset_C^+$.
If this support contained a cycle, let $z$ be a nonzero circulation supported on that cycle.
Then $Q+sz\in\mathcal Q_S$ for every $s\in\R$.
For sufficiently small $|s|>0$, the signs of the nonzero fluxes on the cycle remain unchanged.
Since $m\in(0,1)$ in \eqref{def:reducedenergy}, the mapping $s\mapsto\widehat\E[Q+sz]$ is strictly concave on an interval containing zero, contradicting local minimality.

To prove the complementary statement, namely that every spanning tree of $G$ induces a $C\in\mathcal C$ which is a local minimizer of \eqref{def:E},
let $\widetilde\Eset\subseteq\Eset$ be a spanning tree of $G$.
By \eqref{eq:Szero} and Lemma~\ref{lem:pressure}, there exists an admissible flux $Q^*\in\mathcal Q_S$ supported on $\widetilde\Eset$.
This flux is unique, since the difference of two
admissible fluxes supported on a tree would be a
divergence-free flux on that tree, and hence zero.
Define $C^*$ by \eqref{eq:CofQ} with $Q=Q^*$.
Then $\Eset_{C^*}^+\subseteq\widetilde\Eset$ and
$C^*\in\mathcal C_S$, since every connected component
of $(\Vset,\Eset_{C^*}^+)$ is source-balanced by
\eqref{eq:balance}.

For $D\in\mathcal C$ sufficiently close to $C^*$, define $\widetilde D_{ij}:=D_{ij}$ on $\Eset_{C^*}^+$ and $\widetilde D_{ij}:=0$ elsewhere.
Then $\widetilde D\in F_{C^*}$ and, by uniqueness of the admissible flux on a forest, $Q[\widetilde D]=Q^*$. Consequently, Lemma~\ref{lem:fluxminimum} and the edgewise minimization established in the proof of Lemma~\ref{prop:reduction} give
\[
 \E[\widetilde D]\geq\E[C^*].
\]
If $D=\widetilde D\neq C^*$, the inequality is strict because the scalar edgewise minimizers are unique. It remains to consider $D\neq\widetilde D$.

Let $P\in\mathcal P(\widetilde D)$ be normalized to have zero mean on every active connected component. By the continuity of the normalized pressures established in the proof of Lemma~\ref{lem:gf-regularity}, there exists
$K\geq0$ such that $b_{ij}(P)\leq K$ on $\Eset_{C^*}^0$ for all $D$ sufficiently close to $C^*$. Using \eqref{eq:gf-support} at $\widetilde D$, we obtain
\begin{align*}
 \E[D]
 &\geq \E[\widetilde D]
 +\sum_{(i,j)\in\Eset_{C^*}^0}
 \left(  \frac{\nu}{\gamma}L_{ij}D_{ij}^{\gamma}
 -b_{ij}(P)D_{ij}  \right)\\
 &\geq \E[C^*]
 +\sum_{(i,j)\in\Eset_{C^*}^0}
 \left(  \frac{\nu}{\gamma}L_{ij}D_{ij}^{\gamma}
 - K D_{ij}  \right)
 > \E[C^*],
\end{align*}
where the last inequality holds for $D$ sufficiently close to $C^*$, since $0<\gamma<1$.
Thus $C^*$ is a strict local minimizer of $\E$ with
$\Eset_{C^*}^+\subseteq\widetilde\Eset$.

\medskip
\noindent\textbf{Construction of the global gradient flow.}
We now construct the unique solution of the gradient flow \eqref{eq:gf-frechet-flow} with the absorbing property \eqref{eq:gf-absorbing},
subject to the initial datum $C^0\in\mathcal C$ satisfying $\E[C^0]<\infty$.
Obviously, the minimal element $\left(\partial_F\E(C)\right)^\circ$ of the Fr\'echet subdifferential given by \eqref{eq:gf-frechet} is
\begin{equation*}
 (\partial_F\E(C))^\circ_{ij}
=\begin{cases}
 \nu L_{ij}C_{ij}^{\gamma-1}-b_{ij}(P),
       &(i,j)\in\Eset_C^+,\\
 0,    &(i,j)\in\Eset_C^0,
\end{cases}
\end{equation*}
with $b_{ij}$ given by \eqref{def:bij}.
The expression is independent of the choice of
$P\in\mathcal P(C)$ because the active pressure differences are unique.
Therefore, the gradient flow is locally given by 
\eqref{eq:gf-concave-explicit}. %and has the absorbing property \eqref{eq:gf-absorbing}.
We construct an absorbing solution \eqref{eq:gf-absorbing} by keeping all initially vanishing conductivities, and all conductivities
that vanish subsequently, permanently equal to zero.

We proceed iteratively. In the first step we construct a local solution on the interval $[0,\tau)$ for some $\tau>0$ to be specified later.
We solve \eqref{eq:gf-concave-explicit}
in the relative interior of the face of $\mathcal C$ with active set $\Eset_{C^0}^+$, i.e., in
$F_{C^0}:=\left\{
D\in\mathcal C: \Eset_D^+ = \Eset_{C^0}^+\right\}$.
Every point of $F_{C^0}$ belongs to
$\mathcal C_S$, since its active graph has the same
connected components as that of $C^0$, and, by assumption $\E[C^0]<+\infty$.
If $\Eset_{C^0}^+=\emptyset$, finite energy forces $S=0$, and the constant zero curve satisfies all the claims.

By Lemma~\ref{lem:gf-regularity}, the vector field on $F_{C^0}$ is continuous.
Peano's theorem therefore gives a local classical solution of \eqref{eq:gf-concave-explicit}.
Furthermore, on any sufficiently small convex
neighborhood of a point of $F_{C^0}$, we have
\begin{equation*}
 \left\langle
   \nabla_{\Eset_{C^0}^+} \E(C)-\nabla_{\Eset_{C^0}^+} \E(D),C-D \right\rangle
 \geq -K\|C-D\|^2
\end{equation*}
for some $K\geq0$.
Indeed, the contribution of $\Ekin$ is nonnegative by its convexity established in Corollary \ref{cor:kineticconvex}, while the second derivatives
$\nu L_{ij}(\gamma-1)C_{ij}^{\gamma-2}$ of the metabolic terms are bounded from below on this neighborhood.
For two solutions $C$ and $D$, this yields
\begin{equation*}
 \frac12\frac{\d}{\d t}\|C-D\|^2
 \leq K\|C-D\|^2,
\end{equation*}
and an application of Gronwall's inequality proves local uniqueness.

Along the solution, we have by the chain rule,
\begin{equation*}
 \frac{\d}{\d t}\E[C(t)]
 =
 \left\langle\nabla_{\Eset_{C^0}^+} \E(C(t)),\dot C(t)\right\rangle
 =
 -\|\dot C(t)\|^2,
\end{equation*}
and integration in time yields \eqref{eq:gf-dissipation}, as long as the
solution remains in $F_{C^0}$.
The bound
\begin{equation*}
 \frac{\nu}{\gamma}
 \sum_{(i,j)\in\Eset}L_{ij}C_{ij}(t)^\gamma
 \leq \E[C(t)]\leq\E[C^0]
\end{equation*}
ensures that the trajectory remains bounded.

Suppose that the maximal existence time $\tau>0$ within $F_{C^0}$ is finite.
Then the Cauchy--Schwarz inequality and \eqref{eq:gf-dissipation} give, for any $0\leq s<t<\tau$,
\begin{equation*}
 \|C(t)-C(s)\| \leq |t-s|^{1/2}
 \left(\int_s^t\|\dot C(r)\|^2\,\d r\right)^{1/2}
 \leq
 \sqrt{\E[C^0]}\,|t-s|^{1/2}.
\end{equation*}
Consequently, $C(t)$ has a limit $C^\tau$ as
$t\to\tau^-$.
By lower semicontinuity of $\Ekin$ established in Corollary \ref{cor:kineticconvex} and continuity of
$\Emet$, we have $\E[C^\tau]\leq\E[C^0]<\infty$.
Consequently, $C^\tau\in\mathcal C_S$.
The continuity assertion in Lemma~\ref{lem:gf-regularity} then implies
\begin{equation*}
 \E[C^\tau]=\lim_{t\to\tau^-}\E[C(t)],
\end{equation*}
and so \eqref{eq:gf-dissipation} extends to $t=\tau$.
At least one previously positive conductivity $C_{ij}$ must vanish at $\tau$; otherwise local existence at $C^\tau$ would
extend the solution within $F_{C^0}$, contradicting
maximality.

In the next iteration we extend the solution by
repeating the above construction on the face with active set $\Eset_{C^\tau}^+$, taking $C^\tau$ as the initial datum. Again, all zero entries of $C^\tau$ are kept equal to zero for all $t\geq\tau$.
The same argument as above applies at every subsequent finite endpoint, and each restart removes at least one active edge, so at most
$|\Eset|$ such restarts are possible.
If the active set $\Eset_C^+$ becomes empty, we continue with the constant zero curve.
This yields a global absorbing trajectory satisfying
\eqref{eq:gf-dissipation} and
\begin{equation*}
 C\in C([0,\infty);\mathcal C)
 \cap H^1_{\mathrm{loc}}([0,\infty);\mathcal C).
\end{equation*}
In particular, $\E(C)$ remains finite and the nonlinear Kirchhoff system \eqref{eq:K} remains solvable for all times.
Local uniqueness on each active face, followed by the absorbing condition at each extinction time, proves uniqueness within the absorbing class \eqref{eq:gf-absorbing}.
%Finally, Lemma~\ref{lem:gf-subgradient_nonconv} shows that the minimum-norm Fr\'echet subgradient has the prescribed active coordinates and zero inactive coordinates. Together with \eqref{eq:gf-face-gradient}, this proves \eqref{eq:gf-frechet-flow} and \eqref{eq:gf-concave-explicit} for almost every $t>0$.
\end{proof}

\subsection{Proof of Theorem \ref{thm:main4}}
\begin{proof}
For any $C\in\mathcal C_S$ we have $\Ekin[C]<+\infty$ and
\begin{equation*}
 \frac{\gamma}{\nu}\Ekin[C]\longrightarrow0,
 \qquad
 C_{ij}^{\gamma}\longrightarrow\mathbf1_{\{C_{ij}>0\}}
 \qquad\mbox{as } \gamma\to 0^+.
\end{equation*}
Thus $\E_\gamma^{\mathrm{res}}[C]\to\E_0[C]$.
For $C\in\mathcal C\setminus\mathcal C_S$, both energies equal $+\infty$, so the
pointwise convergence \eqref{eq:gamma-zero-pointwise} holds on all of $\mathcal C$.

For any $C\in\mathcal C_S$, we  reduce $E_C^+$ to a forest $F$ with the same connected components by deletion of a finite number of edges.
By Lemma~\ref{lem:pressure}, these
components $K$ are source-balanced in the sense of \eqref{def:CS}, hence $F\in\mathfrak F_S$ and
\begin{equation*}
 \min_{F\in\mathfrak F_S}
 \sum_{(i,j)\in F}L_{ij}
 \le \sum_{(i,j)\in E_C^+}L_{ij}
 =\E_0[C].
\end{equation*}
Conversely, for any forest $F\in\mathfrak F_S$, choose any $C\in\mathcal C$ such that $C_{ij}>0$ if and only if the edge $(i,j)$ is in $F$.
Lemma~\ref{lem:pressure} ensures that $C\in\mathcal C_S$, and by \eqref{def:E0} we have
$$\E_0[C]=\sum_{(i,j)\in F}L_{ij}.$$
Obviously, $\mathfrak F_S$ is finite and nonempty, since it contains every spanning tree of $G$. Consequently, both minima in \eqref{eq:gamma-zero-forest} are attained and equal.
\end{proof}

%%%%%%%%%%%%%%%%%%%%%%%%%%%%%%%%%%%%%%%%%%%%
\section{Numerical experiments}\label{sec:numerics}
In this section we propose several numerical algorithms for minimizing the flux-based energy functional~\eqref{def:reducedenergy} and compare their performance.
For a fixed graph $G=(\Vset,\Eset)$ and prescribed vector $S\in\R_0^{|\Vset|}$ of sources and sinks, we consider the problem
\begin{equation}
\label{eq:E_normalised_form}
\min_{BQ=S}
\widehat\E_m[Q]
\qquad\mbox{with }
\widehat\E_m[Q] = \sum_{(i,j)\in E}L_{ij}|Q_{ij}|^m,
\end{equation}
where, by a slight abuse of notation, we dropped the multiplicative factor in~\eqref{def:reducedenergy},
and $B\in\R^{|\Vset|\times|\Eset|}$ denotes the oriented incidence matrix of the graph $G$. We recall that $m=\gamma(\eta+1)/(1+\eta\gamma)$.
%The advantage of this normalised form is that the parameter pairs $(\eta, \gamma)$ yielding the same exponent $m$ define the same normalised flux optimisation problem.
In our numerical experiments we shall consider the biologically relevant range $\gamma\in [0,1]$, so that $m\in[0,1]$ for all $\eta>0$.
For $0\leq m<1$, \eqref{eq:E_normalised_form} is a
nonconvex optimization problem, whereas for $m=1$ it is convex. Theorems~\ref{thm:main2}--\ref{thm:main4} guarantee the existence of global minimizers with acyclic support throughout this parameter range.

We consider the leaf-shaped graph with 122 vertices and 323 edges, introduced as a testbed in \cite{HV:2024} and subsequently used in \cite{H:2025}, see the top left panel in Fig.~\ref{fig:optimised_network}.
We prescribe a unit source at the leftmost vertex,
and 121 equal sinks in all other vertices.
Our experiments cover the following eight values for $m$ 
\begin{equation}
m \in\{0,0.1,0.25,0.4,0.5,2 / 3,0.85,1\},
\end{equation}
where the cases $m \in \{0 , 1\}$ are used as limiting benchmark cases. In particular, for $m = 0$ the problem \eqref{eq:E_normalised_form} reduces to the total length of all edges carrying non-zero flux, and the global optimum is the minimum spanning tree \eqref{eq:gamma-zero-forest} of Theorem \ref{thm:main4}.

For $m=1$, the single-source configuration considered here allows us to solve \eqref{eq:E_normalised_form} exactly by
shortest-path routing.
Indeed, let $s\in\Vset$ denote the source vertex and for any other vertex $i\in\Vset$ let $d_i$
be the shortest-path distance from $s$ to $i$ with respect to the edge weights $L_{ij}$.
Then $d_s=0$ and, by triangle inequality, $|d_i-d_j|\leq L_{ij}$ for every $(i,j)\in\Eset$.
Multiplying \eqref{eq:balance} by $d_i$, summing over $i\in\Vset$ and using antisymmetry of the fluxes, we obtain
\begin{equation*}
 \sum_{i\neq s}|S_i|d_i
 =-\sum_{i\in\Vset}S_i d_i
 =\sum_{(i,j)\in\Eset}Q_{ij}(d_j-d_i)
 \leq\sum_{(i,j)\in\Eset}L_{ij}|Q_{ij}|.
\end{equation*}
The lower bound is attained by routing the demand $|S_i|$ of each sink $i\neq s$ along its unique path in a shortest-path tree rooted at $s$, constructed using Dijkstra's algorithm~\cite{Dijkstra}.
Consequently,
\begin{equation*}
 \min_{BQ=S}\widehat\E_m[Q]
 =\sum_{i\neq s}|S_i|d_i
 \qquad\text{for }m=1.
\end{equation*}

Moreover, in Subsection~\ref{Sec6.2} we illustrate the output of our algorithms for the particular value $m = 2/3$. This exponent arises in Murray's classical model of blood vessels, where the metabolic cost proportional to the vessel volume~\cite{Murray} gives $\gamma = 1/2$.
Considering Hagen-Poiseuille flow, i.e., $\eta = 1$, gives $m = 2/3$.

%\subsection{Numerical algorithms}
We consider two families of methods for finding (local) minima in \eqref{eq:E_normalised_form}
- iteratively reweighted $\ell_1$ minimization (IRL1) and discrete descent on spanning trees (DD). Each family has two variants, yielding four component methods and eight standalone or combined pipelines. %(see Subsection~\ref{Sec6.2}).
We first describe IRL1.

\subsection{Iteratively reweighted $\ell_1$ minimization}
We follow the reweighting principle of Cand\`es et al. in~\cite{Candes}. Given a feasible flux $Q^{(k)}$ and a regularization parameter $\varepsilon > 0$, define
\begin{equation}
\label{eq:ell_1_algorithm}
\omega_{ij}^{(k)}
= L_{ij}\bigl(|Q_{ij}^{(k)}|+\varepsilon\bigr)^{m-1},
\qquad 
Q^{(k+1)}
\in \operatorname*{arg\,min}_{BQ=S}
\sum_{(i,j)\in E}\omega_{ij}^{(k)}|Q_{ij}|.
\end{equation}
Edges carrying less flux receive larger weights per unit length $\omega_{ij}^{(k)}/L_{ij}$ when $m<1$, and the parameter $\varepsilon>0$ keeps these weights finite at zero flux.
To interpret the reweighting step for $0 < m <1$, consider the following regularized and rescaled version of $\widehat\E_m$,
\begin{equation}
\label{eq:regularized_objective}
   \widehat\E^\varepsilon_m[Q] :=
    \frac{1}{m} \sum_{(i,j)\in E} L_{ij} [(|Q_{ij}| + \varepsilon)^m - \varepsilon^m].
\end{equation}
Linearizing this expression with respect to the flux magnitudes at $Q^{(k)}$ yields the weights in~\eqref{eq:ell_1_algorithm}. Since~\eqref{eq:regularized_objective} is concave in the flux magnitude, its tangent is an upper bound that agrees with~\eqref{eq:regularized_objective} at the current iterate $Q^{(k)}$. Consequently, an exact weighted $\ell_1$ update does not increase~\eqref{eq:regularized_objective} when $\varepsilon>0$ is fixed. This does not, in general, guarantee the descent of $\widehat\E^\varepsilon_m$. For $m = 1$ we have $\omega_{ij}=L_{ij}$ and \eqref{eq:regularized_objective} reduces to $\widehat\E_m$. In the limit $m\to0^+$, \eqref{eq:regularized_objective} converges to $\sum\limits_{(i,j)\in E} L_{ij} \log(1 + |Q_{ij}|/\varepsilon)$, which can be seen as a penalized regularization of \eqref{def:E0}.

In the single-source network considered here, each weighted subproblem in~\eqref{eq:ell_1_algorithm} is solved exactly by shortest-path routing using Dijkstra's algorithm~\cite{Dijkstra}. The same argument developed earlier for the benchmark case $m = 1$ applies to the subproblems in~\eqref{eq:ell_1_algorithm}, with $\omega_{ij}^{(k)}$ in place of $L_{ij}$.

We implement two variants of IRL1 - the fixed variant (F-IRL1), and the continuation variant (C-IRL1). For $m < 1$, both use the same four initial feasible fluxes and retain the flux with the lowest original energy encountered during the run. F-IRL1 keeps $\varepsilon$ fixed while C-IRL1 adopts a decreasing sequence 
\begin{equation*}
\varepsilon_\ell =a s_\ell \quad \text{for }s_1>\cdots>s_{N_{\varepsilon}}>0 \quad \text{and }a>0.
\end{equation*}
Here, $a$ is a scale parameter and $s_\ell$ are prescribed positive multipliers (see Subsection~\ref{Sec6.2}). A start begins with one initial feasible flux whereas a stage consists of successive reweighting updates at one fixed value of $\varepsilon$. In C-IRL1, the final iterate of each stage is the initial flux for the next stage. The two variants are summarized in Algorithm 1.

\begin{algorithm}
\caption{IRL1}
\begin{algorithmic}[1]
\State If $m = 1$, output the shortest-path routing with edge costs $L_{ij}$ and stop.

\State If $m < 1$, Initialize four feasible fluxes. Use shortest-path routing with edge costs $L_{ij}$ for the first flux and with randomly perturbed edge lengths for the remaining three.

\State Keep $\varepsilon > 0$ constant for F-IRL1. For C-IRL1, use $\varepsilon_\ell =a s_\ell$ for $\ell = 1, \dots, N_\varepsilon$, with $a$ fixed.

\State For each initial flux:
     \begin{itemize}
         \item Calculate the original energy $\widehat\E_m$. If this is the lowest found so far, then record the flux and its energy
         \item For each regularization value $\varepsilon$, in order:
         \begin{itemize}
             \item Initialize $Q^{(0)}$ with the initial flux for the initial stage, or the final iterate of the preceding stage. Set $k = 0$. \item Repeat:
         \begin{itemize}
             \item Calculate $\omega_{ij}^{(k)}$ using~\eqref{eq:ell_1_algorithm}.
             \item Calculate $Q^{(k+1)}$ by shortest-path routing using Dijkstra's algorithm with edge costs $\omega_{ij}^{(k)}$.
             \item Calculate $\widehat\E^\varepsilon_m[Q^{(k+1)}]$. If this is the lowest energy found so far, then record the flux and its energy.
             \item If the maximum absolute change from $Q^{(k)}$ to $Q^{(k+1)}$ is at most the prescribed tolerance, or the iteration limit is reached, stop this stage. Otherwise, increase $k$ by one and repeat.
         \end{itemize}
         \end{itemize}
     \end{itemize}

\State Output the recorded flux with the lowest $\widehat\E_m$ across all starts, stages and iterates.
\end{algorithmic}
\end{algorithm}

\subsection{\textbf{Discrete descent on spanning trees}} 
% Every feasible support on this graph is connected by conservation.
For $0 < m < 1$, Theorem~\ref{thm:main3} implies that the support of every local minimizer is acyclic. Hence every local minimizer is supported on a spanning tree. We adapt the random single-edge exchange method of~\cite{H:2025} to the energy $\widehat\E_m$.

For a spanning tree $T$, conservation uniquely determines the flux $Q(T)$ supported on its edges. Removing an edge from $T$ splits the tree into two connected components. Then, adding an alternative edge between the two components gives a new spanning tree. The new tree is accepted if it lowers $\widehat\E_m$. Let $A$ be one of the components obtained by removing an edge $(i, j)$. The magnitude of the flux on $(i,j)$ is given by
\begin{equation}
\label{eq:edge_flux}
    |Q_{ij}(T)| = \left|\sum_{n \in A} S_n \right|.
\end{equation}
The sum represents the net supply in $A$, and the signs are determined by the chosen edge orientation and conservation so that $BQ(T) = S$.

The two variants of DD differ in how they select the edge to be removed and examine the resulting exchanges. The first variant is random discrete descent (R-DD). One R-DD attempt consists of sampling one tree edge randomly and examining all admissible reconnections for the resulting cut, whether or not an exchange is accepted. Exhaustive discrete descent (E-DD), however, examines every tree edge and every reconnection for each cut. Exhaustiveness refers to the one edge exchange neighborhood of the current spanning tree, not all spanning trees. The steps of this algorithm are detailed in Algorithm 2.

\begin{algorithm}
\caption{DD}
\begin{algorithmic}[1]
\State Initialise a spanning tree and compute the tree's fluxes via~\eqref{eq:edge_flux} then evaluate its energy.

\State Repeat the following steps. For R-DD, stop after the prescribed number of attempts. For E-DD, repeat the full search after each accepted exchange until one of the stopping conditions below is satisfied
    \begin{itemize}
        \item For R-DD, select one current tree edge uniformly at random for removal. For E-DD, consider every current tree edge for removal.
        \item For each selected tree edge, remove it, splitting the tree; then for each connecting non-tree edge add it to form a candidate tree:
        \begin{itemize}
            \item Evaluate the candidate tree's energy using its own conserving flux.
        \end{itemize}
        \item Among all admissible exchanges for the selected cuts, choose one minimizing $\widehat\E_m$.
        \item If a reconnection is recorded and its energy is smaller than the current energy by more than the prescribed tolerance:
        \begin{itemize}
            \item For E-DD, if the maximum number of accepted exchanges has been reached, stop without accepting another exchange
            \item Otherwise, replace the recorded tree edge by the recorded unused edge, and update the flux and energy.
        \end{itemize}
        \item If no sufficiently improving reconnection is found:
        \begin{itemize}
            \item For R-DD, leave the tree unchanged and continue to the next attempt.
            \item For E-DD, stop.
        \end{itemize}
    \end{itemize}

\State Output the final tree, its flux $Q$, and its energy $\widehat\E_m[Q]$.
\end{algorithmic}

\end{algorithm}

\FloatBarrier
\subsection{Numerical experiments}
\label{Sec6.2}
In this subsection we compare the results obtained from eight implemented pipelines. These consist of standalone and hybrid methods. We also explain the numerical settings and parameter selection. The different methods are summarized below.

\begin{center}
\small
\renewcommand{\arraystretch}{1.16}
\begin{tabular}{@{}p{0.27\linewidth}p{0.69\linewidth}@{}}
\hline
\textbf{Method} & \textbf{Returned candidate}\\
\hline
R-DD & Best terminal tree across random-tree starts.\\
E-DD & Best terminal tree across random-tree starts.\\
F-IRL1 & Lowest-energy candidate across starts and fixed $\varepsilon$ iterates.\\
C-IRL1 & Lowest-energy candidate across starts and stages.\\
F-IRL1 + R-DD & F-IRL1 output refined by R-DD.\\
F-IRL1 + E-DD & F-IRL1 output refined by E-DD.\\
C-IRL1 + R-DD & C-IRL1 output refined by R-DD.\\
C-IRL1 + E-DD & C-IRL1 output refined by E-DD.\\
\hline
\end{tabular}
\end{center} 
\vspace{5mm}
In each hybrid method, IRL1 first selects its output according to Algorithm $1$. Then, DD as illustrated by Algorithm $2$ is applied to the returned tree.

\subsubsection{\textbf{Numerical settings}} 
We use the prescribed graph for all experiments. Although both F-IRL1 and C-IRL1 use shortest-path routing with edge costs $L_{ij}$ for the first flux, we multiply each edge length by the exponential of a random variable uniformly distributed on $[-2, 2]$ for the remaining three starts. Furthermore, we set $N_\varepsilon = 5$ and use 
\begin{equation*}
    (s_1, s_2, s_3, s_4, s_5) = (0.1, 0.03, 0.01, 0.003, 0.001) \text{ and } \varepsilon_\ell = a s_\ell
\end{equation*}
for C-IRL1, where $a$ remains fixed and its values are given later when we discuss parameter selection. Each IRL1 stage stops when the maximum absolute change in the flux is at most $10^{-10}$, or after $100$ updates have been produced. For $m < 1$, each of the four starts comprises one stage for F-IRL1 and five stages for C-IRL1.

Standalone R-DD and E-DD use the same four initial spanning trees for each evaluation run. Each tree is obtained by Kruskal's algorithm~\cite{Kruskal} with independent random edge costs, each given by the mean of two independent uniform random variables on $[0,1]$. This procedure does not sample spanning trees uniformly. Each method returns the terminal tree with the lowest $\widehat\E_m$ among its four starts. In a hybrid method, DD is applied once, starting from the returned tree by IRL1. R-DD performs 300 cut attempts per initial tree. E-DD examines the full single-edge exchange neighborhood after each accepted exchange and stops when no exchange decreases $\widehat\E_m$ by more than $10^{-12}$, subject to a limit of $10,000$ accepted changes per starting tree. The same acceptance tolerance is used for R-DD.
\subsubsection{\textbf{Parameter selection}} 
For each value of $m$, we tune the six IRL1-based methods separately. For the methods starting with F-IRL1, we test $\varepsilon \in \{10^{-4}, 10^{-3}, 0.005,0.01,0.02, \allowbreak 0.05,0.1,0.3\}$, and for those starting with C-IRL1, we test $a \in \{0.1, 0.3, 1, 3\} \cup \{10, 15, 20,\cdots \allowbreak, 100\}$. For each candidate parameter, we run the complete method once and then select the value giving the lowest output $\widehat\E_m$. The same random seed is used for all tuning trials at a fixed $m$. If two tested values give the same minimum energy we select the smaller value. At $m=1$, tuning is unnecessary as the IRL1 weights in~\eqref{eq:ell_1_algorithm} become independent of the regularization parameter. 

\begin{figure}[htbp]
    \centering
    \includegraphics[width=0.95\linewidth]{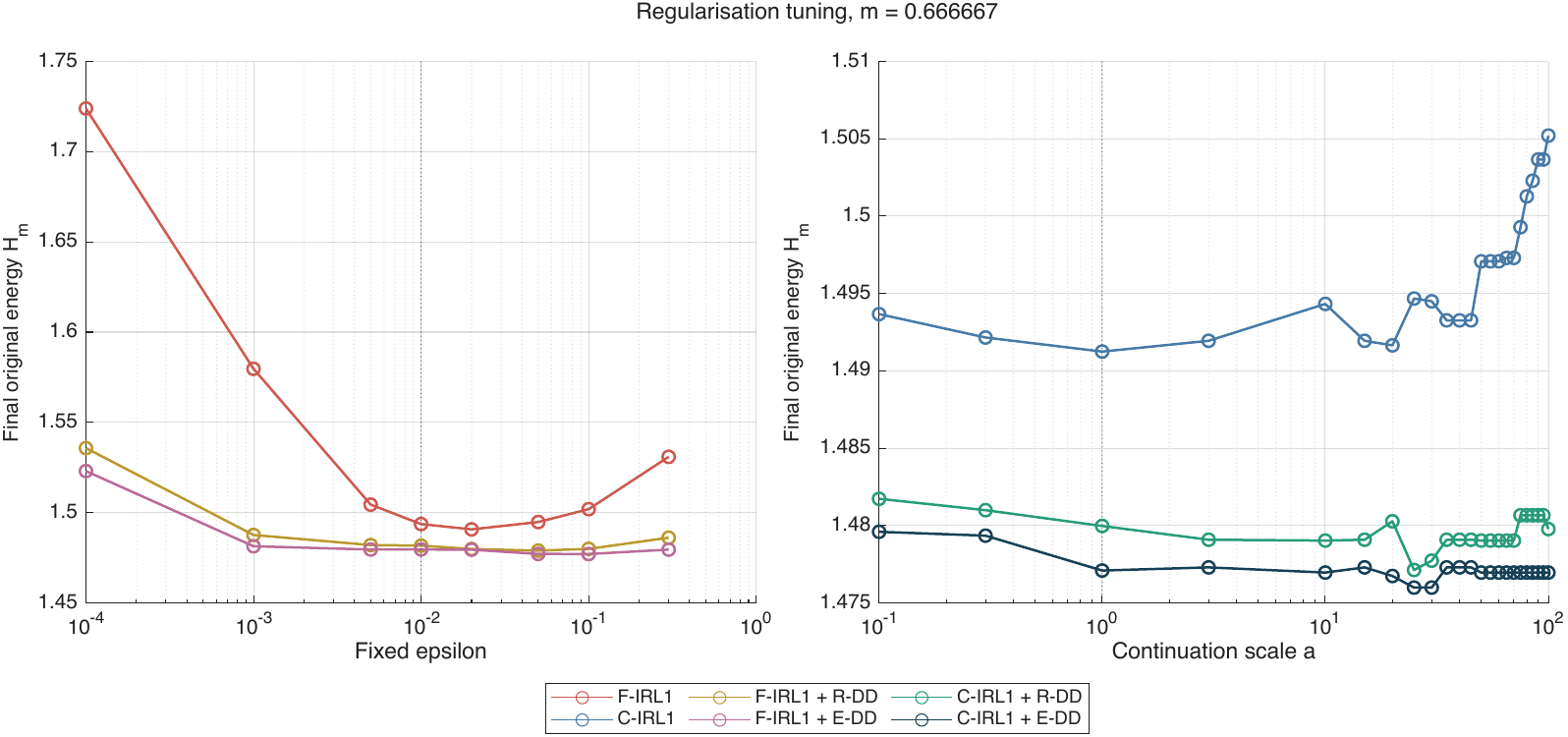}
    \caption{Regularisation tuning at $m = 2/3$. Each point is the original energy returned by one complete tuning run. The dotted lines mark the default settings $\varepsilon = 0.01$ and $a = 1$.}
    \label{fig:Regu_Tuning}
\end{figure}

Figure~\ref{fig:Regu_Tuning} shows the tuning results at $m = 2/3$. The values of $\varepsilon$ that gave the lowest energies are $0.02$ for F-IRL1, $0.05$ for F-IRL1 + R-DD and $0.1$ for F-IRL1 + E-DD. The selected continuation scales are $a = 1$ for C-IRL1 and $a = 25$ for C-IRL1 hybrid methods. For F-IRL1, decreasing $\varepsilon$ does not necessarily improve the original energy; it is approximately $1.72391$ at $\varepsilon=10^{-4}$, compared with 1.49076 at $\varepsilon=0.02$. The two hybrid methods starting with F-IRL1 are less sensitive to $\varepsilon$ over this grid. The different selected parameters also show why we tune each complete method separately. 

\subsubsection{\textbf{Energy and runtime}}
After selecting the parameters, we keep them fixed and perform twenty runs for each method and each value of $m$, resulting in $1280$ runs in total. The evaluation seeds differ from the tuning seeds and are shared across methods within each repetition. This does not give identical initial trees across all methods. The experiments were run in MATLAB R$2026$b on a $2024$ MacBook Pro with an Apple M4 processor and $24$ GB of memory. The measured time covers a complete method call, including initialization, all starts and stages, and any discrete descent. It excludes parameter selection, data loading, plotting, and saving the results. 

\begin{figure}[htbp]
    \centering
    \includegraphics[width=0.95\linewidth]{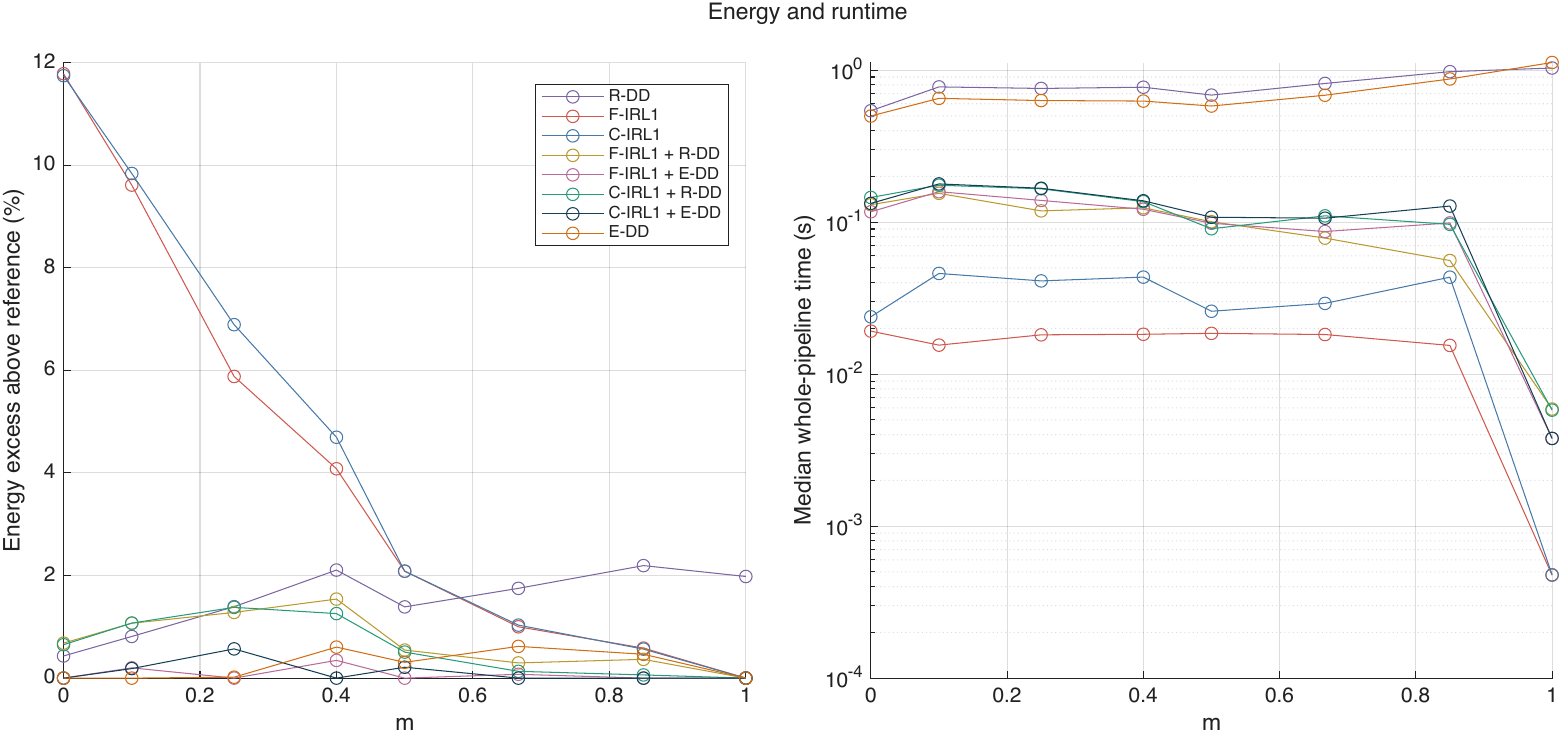}
    \caption{Median energy excess and median elapsed time over the twenty evaluation runs for each method and each value of $m$. The reference for $m=0$ and $m=1$ is the exact minimum. For $0<m<1$, we use the smallest of the eight methods’ median energies as the reference.}
    \label{fig:run_time}
\end{figure}

Figure~\ref{fig:run_time} demonstrates the percentage by which each method's median energy exceeds the reference energy (left) and its median elapsed time (right). For $m \in \{0, 1\}$, we use the exact minimum as the reference, whereas for $0 < m <1$, we use the lowest median energy observed among the eight methods at that $m$. The comparison is made at fixed $m$. F-IRL1 is the fastest method for every tested $m < 1$, with median times between $0.0154$ and $0.0192$ seconds. Among the six intermediate exponents $m$, standalone E-DD gives the lowest median energy at $m=0.1$, F-IRL1 + E-DD at $m=0.25$ and 0.5 and C-IRL1 + E-DD at $m=0.4,2 / 3$ and 0.85. At $m=0.85$, the median energies of the two E-DD hybrids differ by only $1.4 \times 10^{-6}$. Also, both F-IRL1 + E-DD and C-IRL1 + E-DD yield lower median energy and shorter median runtime than standalone R-DD. This does not extend to F-IRL1 + R-DD and C-IRL1 + R-DD for all $m$. For $m \in \{0, 0.1$\}, their median energies are higher than that of standalone R-DD. Moreover, starting from the same four initial trees, standalone E-DD gives a lower median energy than standalone R-DD at all eight exponents and a shorter median runtime at every tested $m < 1$. At $m = 2/3$, their median energies are $1.48513$ and $1.50182$, respectively, and their median runtimes are $0.683$ and $0.816$ seconds.

The endpoint cases allow comparison with exact optima. At $m=0$, the median energies of E-DD, F-IRL1 + E-DD and C-IRL1 + E-DD
equal the minimum spanning tree cost, approximately $8.8465238$. Exchanging two edges changes the energy at $m =0$ according to $L_\text{added} - L_\text{removed}$, and every spanning tree whose total length is not a minimum admits a strictly length decreasing single-edge exchange. Since E-DD examines all admissible exchanges after each accepted exchange, it reaches a minimum spanning tree if it continues until no such exchange remains. This explains why E-DD is particularly effective at this endpoint. At $m = 1$, all methods except standalone R-DD achieve the shortest-path optimum, approximately $0.8582668$, whereas the median for standalone R-DD is $1.98\%$ higher. The sharp decrease in the IRL1 runtimes at this endpoint as shown in Figure~\ref{fig:run_time} reflects the reduction to one shortest-path solve to attain the minimum in the IRL1 stage. 

\begin{figure}[htbp]
    \centering
    \includegraphics[width=0.95\linewidth]{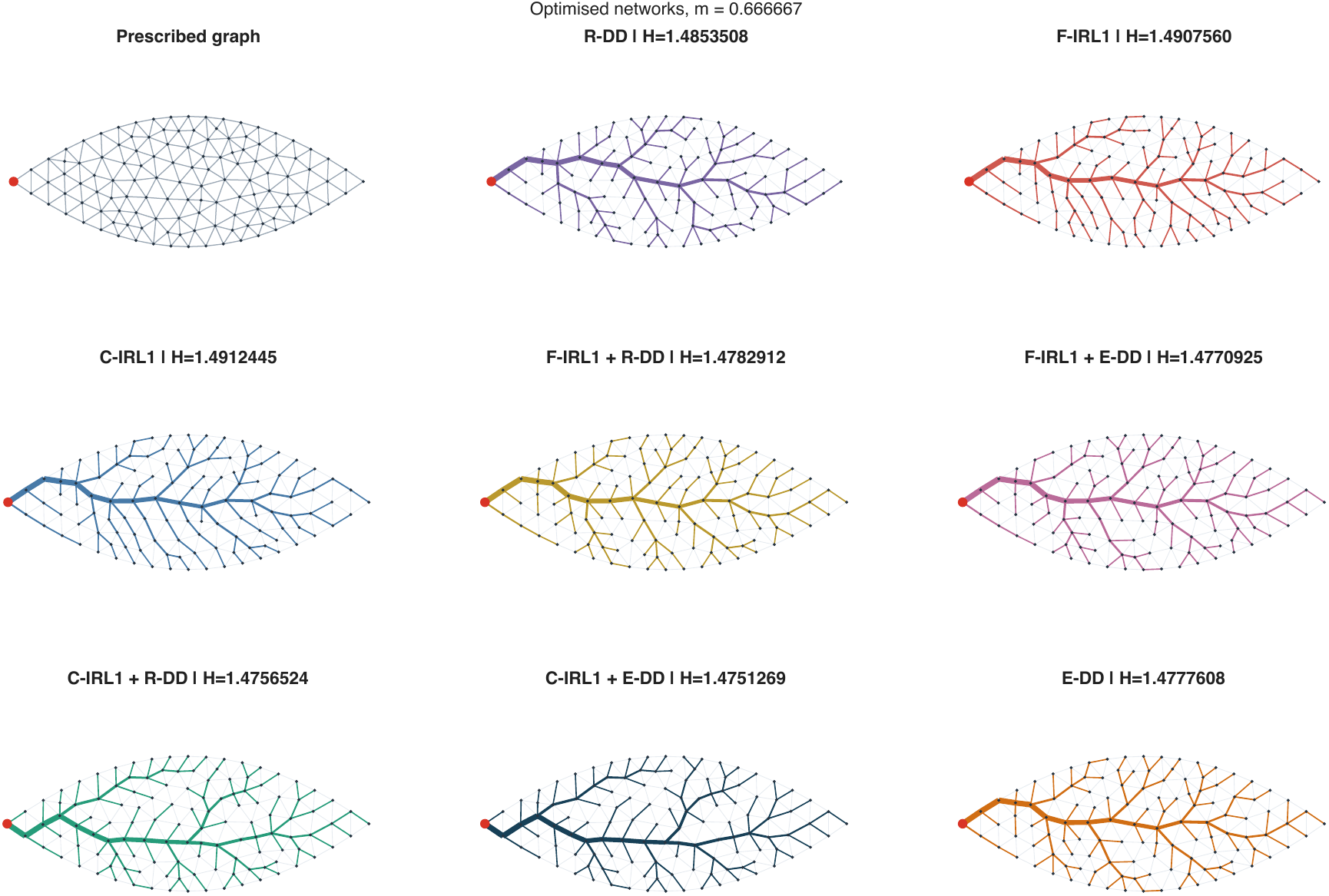}
    \caption{Prescribed graph and optimised networks at $m=2/3$. Each method is represented by its lowest-energy output among twenty evaluation runs. The red vertex is the source and different colors distinguish the methods.}
    \label{fig:optimised_network}
\end{figure}

Figure~\ref{fig:optimised_network} shows the prescribed graph and the lowest-energy network
among the twenty evaluation outputs of each method at $m = 2/3$. Despite the close energy values of the various methods in the figure, they yield different branching patterns. The edge width in Figure~\ref{fig:optimised_network} increases with the square root of the flux magnitude normalised by the largest magnitude in that panel. This is chosen to keep smaller-flow branches visible while still making the main transport branches thicker. The lowest individual energy is $1.47512..$ from C-IRL1 + E-DD. This is the best-run value, and it differs from the median energy $1.47599..$ used in Figure~\ref{fig:run_time}. Overall, the results support the E-DD refinement as an effective addition to IRL1 for the prescribed graph.

%%%%%%%%%%%%%%%%%%%%%%%%%%%%%%%%%%%%%%%%%


\begin{thebibliography}{99}

\bibitem{AAFM:2016}
G. Albi, M. Artina, M. Fornasier, P. Markowich:
\emph{Biological transportation networks: Modeling and simulation.}
Analysis and Applications 14(1) (2016), pp. 185--206.
% DOI: 10.1142/S0219530515400059

\bibitem{ABHMS:2017}
G. Albi, M. Burger, J. Haskovec, P. Markowich, M. Schlottbom:
\emph{Continuum modeling of biological network formation.}
In: N. Bellomo, P. Degond, E. Tadmor (eds.),
Active Particles, Volume 1: Advances in Theory, Models, and Applications.
Birkh\"auser, Cham, 2017, pp. 1--48.
% DOI: 10.1007/978-3-319-49996-3_1

\bibitem{AH:2026}
N. J. Alves, J. Haskovec: \emph{Rigorous dense graph limit of a model for biological transportation networks.}
SIAM J. Math. Anal. 58 (2026), pp. 3528--3550.
%{\tt doi:} \href{https://epubs.siam.org/doi/full/10.1137/25M1780560}{10.1137/25M1780560}

\bibitem{ABC:2024}
C. Astuto, D. Boffi, F. Credali:
\emph{Finite element discretization of a biological network formation system: A preliminary study.}
In: C. Par\'es, M.J. Castro, T. Morales de Luna,
M.L. Mu\~noz-Ruiz (eds.),
Hyperbolic Problems: Theory, Numerics, Applications, Volume II.
SEMA SIMAI Springer Series, vol. 35,
Springer, Cham, 2024, pp. 247--257.

\bibitem{ABHMR:2022}
C. Astuto, D. Boffi, J. Haskovec, P. Markowich, G. Russo:
\emph{Comparison of two aspects of a PDE model for biological network formation.}
Mathematical and Computational Applications 27(5) (2022), article 87.
% DOI: 10.3390/mca27050087

\bibitem{ABHMR:2025}
C. Astuto, D. Boffi, J. Haskovec, P. Markowich, G. Russo:
\emph{Asymmetry and condition number of an elliptic-parabolic system for biological network formation.}
Communications on Applied Mathematics and Computation 7(1) (2025), pp. 78--94.
% DOI: 10.1007/s42967-023-00297-3

\bibitem{BoydVandenberghe}
S.~Boyd and L.~Vandenberghe:
\emph{Convex Optimization},
Cambridge University Press, 2004.

\bibitem{Brezis:1971}
H. Br\'ezis,
\emph{Propri\'et\'es r\'egularisantes de certains semi-groupes non lin\'eaires},
Israel J. Math. {9} (1971), pp. 513--534.
% doi:10.1007/BF02771467

\bibitem{BHMR:2019}
M. Burger, J. Haskovec, P. Markowich, H. Ranetbauer: \emph{A mesoscopic model of biological transportation networks.}
Comm. Math. Sci., Vol. 17, No. 5 (2019), 1213--1234.
%{\tt doi:} 10.4310/CMS.2019.v17.n5.a3

\bibitem{Candes}
E. J. Cand\`es, M. B. Wakin, and S. P. Boyd: \emph{Enhancing sparsity by reweighted $\ell_1$ minimization.}
Journal of Fourier Analysis and Applications 14 (2008), 877–905.
%https://web.stanford.edu/~boyd/papers/rwl1.html

\bibitem{Dijkstra}
E. W. Dijkstra: \emph{A note on two problems in connexion with graphs.}
Numerische Mathematik, 1 (1959), 269--271.
%https://doi.org/10.1007/BF01386390

\bibitem{FJMP:2019}
D. Fang, S. Jin, P. Markowich, B. Perthame:
\emph{Implicit and semi-implicit numerical schemes for the gradient flow of the formation of biological transport networks.}
SMAI Journal of Computational Mathematics 5 (2019),
pp. 229--249.
% DOI: 10.5802/smai-jcm.59

\bibitem{H:2025}
J. Haskovec:
\emph{Numerical approach to centrality of optimal
transportation networks.}
In: Numerical Mathematics and Advanced Applications
ENUMATH 2023, Volume 1.
Lecture Notes in Computational Science and Engineering, vol. 153, Springer, Cham, 2025, pp. 406--414.
% DOI: 10.1007/978-3-031-86173-4_41

\bibitem{HJKM:2019}
J. Haskovec, H. J\"onsson, L.M. Kreusser, P.A. Markowich: \emph{Auxin transport model for leaf venation.}
Proc. R. Soc. A 475: 20190015 (2019).
%{\tt doi:} 10.1098/rspa.2019.0015

\bibitem{HKM:2019}
J. Haskovec, L.-M. Kreusser and P. Markowich,
\emph{ODE and PDE based modeling of biological transportation networks,}
Comm. Math. Sci., 17 (2019), pp. 1235--1256.
%{\tt doi:} 10.4310/CMS.2019.v17.n5.a4.

\bibitem{HKM:2019b}
J. Haskovec, L.M. Kreusser, P. Markowich:
\emph{Rigorous continuum limit for the discrete network formation problem.}
Comm. Partial Differential Equations 44(11) (2019),
pp. 1159--1185.
% DOI: 10.1080/03605302.2019.1612909

\bibitem{HMP:2015}
J. Haskovec, P. Markowich, B. Perthame:
\emph{Mathematical analysis of a PDE system for biological
network formation.}
Comm. Partial Differential Equations 40(5) (2015),
pp. 918--956.
% DOI: 10.1080/03605302.2014.968792

\bibitem{HMPS:2016}
J. Haskovec, P. Markowich, B. Perthame, M. Schlottbom:
\emph{Notes on a PDE system for biological network formation.}
Nonlinear Analysis 138 (2016), pp. 127--155.
% DOI: 10.1016/j.na.2015.12.018

\bibitem{HMP:2022}
J. Haskovec, P. Markowich and G. Pilli, \emph{Tensor PDE model of biological network formation,}
Comm. Math. Sci., 20 (2022), pp. 1173--1191.

\bibitem{HMP:2023}
J. Haskovec, P. Markowich and S. Portaro, \emph{Emergence of biological transportation networks as a self-regulated process,}
Discrete Contin. Dyn. Syst., 43 (2023), pp. 1499--1515.
%doi: 10.3934/dcds.2022159

\bibitem{HMZ:2026}
J. Haskovec, P. Markowich, S. Zampini:
\emph{Gradient flows for the $p$-Laplacian arising from biological network models: A novel dynamical relaxation approach.}
Mathematics and Mechanics of Solids 31(3) (2026),
pp. 708--731.
% DOI: 10.1177/10812865261427382

\bibitem{HV:2024}
J. Haskovec and J. Vyb\'{i}ral:
\emph{Robust network formation with biological applications.}
Networks and Heterogeneous Media 19(2) (2024), pp. 771--799.
%doi: 10.3934/nhm.2024035

\bibitem{HZW:2021}
Q. Hong, J. Zhao, Q. Wang:
\emph{Energy-production-rate preserving numerical approximations to network generating partial differential equations.}
Computers \& Mathematics with Applications 84 (2021), pp. 148--165.
% DOI: 10.1016/j.camwa.2020.11.014


\bibitem{Hu-Cai}
D. Hu and D. Cai, \emph{Adaptation and optimization of biological transport networks,}
Phys. Rev. Lett., 111 (2013), pp. 138701.

\bibitem{Hu-Cai-19}
D. Hu and D. Cai, \emph{An optimization principle for initiation and adaptation of biological transport networks,}
Comm. Math. Sci. 17 (2019), pp. 1427--1436.

\bibitem{Kruskal}
J.~B. Kruskal: \emph{On the shortest spanning subtree of a graph and the traveling salesman problem.}
Proceedings of the American Mathematical Society 7 (1956), pp.~48--50.
%\doi{10.1090/s0002-9939-1956-0078686-7}

\bibitem{Leite:2024}
D. Leite, C. De Bacco: \emph{Similarity and economy of scale in urban transportation networks and optimal transport-based infrastructures.}
Nat Commun. 2024 Sep 12;15(1):7981. 
%doi: 10.1038/s41467-024-52313-6. PMID: 39266572; PMCID: PMC11393328.

\bibitem{Lona:2022}
A. Lonardi, M. Putti, C. De Bacco: \emph{Multicommodity routing optimization for engineering networks.}
Sci Rep. 2022 May 6;12(1):7474.
%doi: 10.1038/s41598-022-11348-9. PMID: 35523923; PMCID: PMC9076927.

\bibitem{Lynch}
Lynch, S., Nama, N. and Figueroa, C.A.: \emph{Effects of non-Newtonian viscosity on arterial and venous flow and transport.} Sci Rep 12, 20568 (2022). %https://doi.org/10.1038/s41598-022-19867-1

\bibitem{Murray}
C. Murray, \emph{The physiological principle of minimum work. I. the vascular system and the cost of blood volume.}
Proc. Natl. Acad. Sci. USA, 12 (1926), pp. 207-214.

\bibitem{Papa:2018}
L. Papadopoulos, P. Blinder, H. Ronellenfitsch, F. Klimm, E. Katifori, D. Kleinfeld, D. S. Bassett:
\emph{Comparing two classes of biological distribution systems using network analysis.}
PLoS Comput Biol. 2018 Sep 7;14(9):e1006428. 
%doi: 10.1371/journal.pcbi.1006428. PMID: 30192745; PMCID: PMC6145589.

\bibitem{Rockafellar:1970}
R.~T. Rockafellar:
\emph{On the maximal monotonicity of subdifferential mappings}.
Pacific J. Math. \textbf{33} (1970), no.~1, pp.~209--216.
% doi:10.2140/pjm.1970.33.209
\end{thebibliography}
\end{document}